\documentclass[12pt,a4paper,reqno]{amsart}
\usepackage[margin=26mm]{geometry}
\usepackage[T1]{fontenc}
\usepackage[british]{babel}
\usepackage{amssymb}
\usepackage{graphicx,color}
\usepackage{tikz}
\usepackage{booktabs}
\usepackage{csquotes}
\usepackage{placeins}
\usepackage[nosort,noadjust]{cite}
\usepackage[hidelinks,pdfusetitle]{hyperref}
\makeatletter
\renewcommand{\paragraph}{\@startsection{paragraph}{4}%
  \z@\z@{-\fontdimen2\font}{\normalfont\bfseries\boldmath}}
\makeatother
\numberwithin{equation}{section}
\newtheorem{theorem}{Theorem}[section]
\newtheorem{proposition}{Proposition}[section]
\newtheorem{corollary}{Corollary}[section]
\theoremstyle{remark}
\newtheorem{remark}{Remark}[section]

\newcommand{\dd}{\,\mathrm{d}}
\newcommand{\vo}{\mathring{v}}
\newcommand{\wo}{\mathring{w}}
\newcommand{\eo}{\mathring{e}}
\newcommand{\NT}{|\!|\!|}
\newcommand{\wh}{\widehat}
\newcommand{\eps}{\epsilon}
\newcommand{\IntO}{\int\limits_\Omega}
\newcommand{\res}{\mathcal R}
\def\dvg{{\rm div}}
\def\Dvg{{\rm Div}}
\def\cP{{\mathcal P}}

\def\mean#1{\boldsymbol\{\,#1\,\boldsymbol\}}
\newcommand{\papertitle}
{A POSTERIORI ERROR ESTIMATES FOR THE FICTITIOUS DOMAIN APPROXIMATIONS OF THE STOKES PROBLEM}
\title[Errors of FDM for the Stokes problem]{\papertitle}
\hypersetup{pdftitle={\papertitle}}
\author{B. Kozlov}
\thanks{Peter the Great St. Petersburg Polytechnic University, Polytechnicheskaya 29, 195257, St. Petersburg, Russia; email: kozlov.bv@edu.spbstu.ru}
\author{S. Repin}
\thanks{St. Petersburg Department of   V. A. Steklov Institute of Mathematics,
             Fontanka 27, 191011, St. Petersburg, Russia; 
             email: repin@pdmi.ras.ru}
\dedicatory{Dedicated to the memory of Prof. Yu. A. Kuznetsov}

\begin{document}
\begin{abstract}
The article derives guaranteed and fully computable error estimates for approximate solutions to the Stokes problem in 
domains with complex geometry.
One of the best-known methods developed for solving problems in complex domains—the fictitious domain 
method (FDM)—is examined.
In this method, approximations are computed on structured grids
covering geometrically simple \enquote{extended} domains. Guaranteed error control requires
estimates of two separate errors. The error caused by the change
in geometry is the first. It can be viewed as a modelling error that arises
as a result of replacing the original boundary value problem
 by an extended one. The second error (the approximation error) arises
when the extended problem is discretized.
We use previously established a posteriori estimates of functional type to obtain
guaranteed and realistic bounds on both errors. The estimates are
derived by general functional methods, contain no mesh-dependent
constants, and are valid for approximations of different types.  They are applicable to
 conforming approximations
(that exactly satisfy the prescribed boundary condition) and to
nonconforming approximations generated by the FDM. Numerical experiments in the final section demonstrate the efficiency
of the proposed estimates.
\end{abstract}
\maketitle
\section{Introduction}

Let $\Omega \subset \mathbb{R}^d$ $(d = 2,3)$ be a bounded domain
with Lipschitz boundary $\Gamma$. We consider the following Problem $\cP$:
find $u(x)$ and $p(x)$ such that
\begin{alignat}{2}
- \operatorname{Div}\sigma + \rho^2 u &= f - \nabla p &&
\quad \text{in } \Omega, \label{st-mom}\\
\sigma &= \nu \varepsilon(u) &&\quad \text{in } \Omega, \label{st-stress}\\
\operatorname{div} u &= 0&&\quad \text{in } \Omega,\label{st-div}\\
u &= 0 &&\quad \text{on } \Gamma. \label{st-bnd}
\end{alignat}
Here $u$ is the velocity field, $p$ is the pressure, $\varepsilon(u)$ 
is the symmetric part of $\nabla u$, $\nu$ is the viscosity, and $f$ 
is the external force. In general, $\nu$ and $\rho$ may be functions 
in $L_\infty(\Omega)$ such that 
$0<\nu_{\ominus}\leq\nu \leq\nu_{\oplus}$ and $0\leq\rho\leq\rho_{\oplus}$. The problem
(\ref{st-mom})--(\ref{st-bnd}) arises after time discretization of the evolutionary
Stokes problem.

Let $\mathbb{M}_s^{d\times d}$ be the space of symmetric
$d\times d$ matrices (tensors) equipped with the Euclidean norm.
We use the symbol $:$ for the inner product 
in $\mathbb{M}^{d\times d}$ and $\cdot$ for the inner product in $\mathbb{R}^d$.
Next, 
 $$
 \widetilde{L}_2(\Omega):=\Bigl\{g\in L_2(\Omega)\,\mid\, 
 \mean{g}_\Omega:=\frac{1}{|\Omega|}\int_\Omega g\dd x=0\Bigr\}
 $$ 
 and
 $V(\Omega):=W^{1,2}(\Omega,\mathbb{R}^d)=H^1(\Omega,\mathbb{R}^d)$.
The subspace $V_0(\Omega)\subset V(\Omega)$ consists of the functions 
vanishing on $\Gamma$. Also, we  define the spaces
\begin{align*}
Y(\Omega) &:= L_2(\Omega,\mathbb{R}^d), \quad
&H(\Omega, \operatorname{div}) := \{\, v\in Y(\Omega) : \operatorname{div}v \in L_2(\Omega) \,\}, \\
\Sigma(\Omega) &:= L_2(\Omega,\mathbb{M}_s^{d\times d}), \quad
&H(\Omega, \operatorname{Div}) := 
\{\, \tau\in \Sigma(\Omega) : \operatorname{Div}\tau \in Y(\Omega) \,\},
\end{align*}
where different notation ($\dvg$ and $\Dvg$) is used for the divergence of vector-
and tensor-valued functions.
The norms in $L_2(\Omega)$, $Y(\Omega)$, and $\Sigma(\Omega)$ are all denoted
by $\|\cdot\|_{\Omega}$. We also define the weighted norms
\[
\|\tau\|_{\nu, \Omega}^{2} := \int\limits_{\Omega} \nu |\tau|^2\dd x,
\qquad
\|\tau\|_{\nu^{-1}, \Omega}^{2} := \int\limits_{\Omega} \nu^{-1} |\tau|^2\dd x.
\]
$H(\Omega, \operatorname{div})$ and $H(\Omega, \operatorname{Div})$
are Hilbert spaces equipped with the norms
\[
\|q\|_{\operatorname{div},\Omega}^{2} = 
\|q\|^{2}_\Omega + \|\operatorname{div}q\|^{2}_\Omega
\quad\text{and}\quad
\|\tau\|_{\operatorname{Div},\Omega}^{2} = \|\tau\|^{2}_\Omega + \|\operatorname{Div}\tau\|^{2}_\Omega,
\]
respectively. Subspaces of $H(\Omega, \operatorname{div})$
consisting of solenoidal fields are denoted by the letter $S$. 
In particular, $\mathring{S}^{1}(\Omega)$ denotes the closure
(with respect to the norm
$\|\nabla v\|_\Omega$) of  smooth solenoidal functions compactly supported in $\Omega$.

Henceforth, we assume that
$f \in Y(\Omega)$.
The  generalized solution
$u \in \mathring{S}^{1}(\Omega)$ satisfies the relation
\begin{equation}
a(u,w)=
\int\limits_{\Omega} f \cdot w\dd x\qquad\forall w \in \mathring{S}^{1}(\Omega),
\label{st-sol}
\end{equation}
where
\begin{equation}
a(u,w) :=
\int\limits_{\Omega}
\bigl(\nu \varepsilon(u) : \varepsilon(w) + \rho^{2} u \cdot w\bigr)\dd x.
\label{st-rhs}
\end{equation}
If a larger  space of test functions is used, then the solution is defined as
$u \in \mathring{S}^{1}(\Omega)$ and $p \in \widetilde{L}_{2}(\Omega)$ such that
\begin{equation}
a(u,w) =
\int\limits_{\Omega}
\bigl(f \cdot w + p\,\operatorname{div} w\bigr)\dd x\qquad \forall w \in V_{0}(\Omega).
\label{st-var}
\end{equation}

%%%%%%%%%%%%%%%%%%%%%%%%%%%%%%%%%%

The Stokes problem is one of the simplest and best-studied models in mathematical fluid dynamics.
However, from the computational viewpoint, this problem is quite complex, as the solution is defined within a subspace 
that constitutes the kernel of a differential operator.
There are various methods for overcoming the difficulties that arise, as well as an extensive body of literature 
devoted to the numerical analysis of such problems (e.g., see \cite{GiraultRaviart1986,Mathew,Te}).
Naturally, these specific difficulties also emerge in a posteriori analysis where 
one needs computable estimates of the distance to the set of solenoidal fields (see \cite{Repin2015}
and the references therein).

In this paper, we consider approximations generated by the Fictitious Domain Method (FDM)
used to solve Stokes-type problems in geometrically complex domains.
It is important to outline that FDM approximations need not satisfy additional conditions (extra regularity,
Galerkin orthogonality, special properties of meshes, etc.) that are often used in various a posteriori error indicators.
Therefore, our analysis relies on the a posteriori error estimates
of  functional type, which are valid for any approximation in the basic energy
space (see \cite{RepinGruyter} and references cited therein). However, FDM approximations 
may not satisfy the prescribed
boundary conditions of the basic problem (so that they should be viewed as
nonconforming approximations). 
Consequently, the estimates need to be properly adapted to the analysis of FDM
approximations.
In the context of diffusion problems, this issue was briefly considered in \cite{ReSabook}, and in \cite{KoRe2026} the reader will find a comprehensive analysis, including the verification 
of estimates through a series of numerical examples.

The paper is organized as follows. In Section 2, we give a concise overview of the FDM applied to the Stokes
problem, and Section 3 contains the necessary results related to a posteriori estimates of the functional type that
are used in the subsequent sections. Section 4 is devoted to the analysis of errors that arise if the original problem (which
may have a complex geometry) is replaced by the extended problem posed in a relatively simple domain.
Since these errors are generated by replacing one mathematical model by another one, they may be called {\em modelling errors}.  Here the main result is presented in Theorem 4.1, which characterises
the modelling error in terms of the velocity function. Errors for the pressure function satisfy the estimate (\ref{p-fdm}).
In Section 5, we consider approximations computed by the FDM. 
The analysis is applicable to a wide range of approximations (for example, to FEMs
or spectral approximations of various types). We deduce guaranteed and fully computable error bounds
that hold for numerical solutions computed by the FDM. These estimates are verified in the final Section 6,
where we consider two problems. The first problem has a known exact solution and the second one
 is a typical test problem 
related to flow of a viscous fluid through a tube with an obstacle.
%%%%%%%%%%%%%%%%%%%%%%%%%%%%%%%%%%%%%%%%%%%%%%%%%%%%%%%%%
\section{The fictitious domain method}
FDM is an effective tool for 
solving boundary value problems in complex geometries.
In this method, the original problem in $\Omega$ is replaced by a problem 
in a geometrically 
simpler extended domain $\widehat\Omega\supset\Omega$, which has a Lipschitz
boundary $\widehat{\Gamma}$.
The boundary conditions on $\Gamma$ are enforced through 
penalty terms or additional constraints.

The general principles of the FDM and its application to elliptic problems
are presented in many publications (see
\cite{AngotBrinkman1999,GlowinskiKuznetsov2007,GlowinskiPanPeriaux1994,KuzLip,Saul,Vab}
and publications cited therein).
The simple geometry of $\widehat\Omega$ allows the use of
structured grids and efficient algorithms designed for them~\cite{DashevskiEtAl2002,MarchukKuznetsovMatsokin1986}.
Fast algorithms for solving the Stokes problem using FDM
were proposed in \cite{Borgers1990,ShenWen2026}. In the FDM implementation 
of \cite{GlowinskiPanPeriaux1994},
fast solvers are used for the Stokes problems that arise from time discretization
and operator splitting of the Navier--Stokes equations.
A parallel implementation of the FDM for simulating the motion of solid particles
in a fluid is presented in \cite{YuEtAl2016}.
Efficient preconditioning strategies for fictitious domain formulations of the Stokes problem
are described in \cite{BenziEtAl2026}.

For the Stokes problem, the convergence of FDM approximations was studied in detail for three formulations:
with a penalty in the lower-order term \cite{AngotBrinkman1999,ZhouL22018},
with a penalty added to the main differential operator \cite{zhou2017}, and with an intermediate case (mixed penalty)
considered in \cite{AngotBrinkman1999}. Error estimates for finite element approximations were 
 obtained in \cite{ZhouL22018,zhou2017} and other publications.
Convergence of the FDM for the Navier--Stokes equations was studied in
\cite{AguayoCarrillo2022,AngotBruneauFabrie1999}.
Alternative formulations of FDM  are discussed in \cite{cutfem,xfemfdm}.

Henceforth, we consider the following three penalty versions of FDM for the Stokes problem,
where $0<\epsilon\le1$ is the penalty parameter.
\paragraph*{Extended problem $\wh\cP_1$.}
In this formulation, the penalty enters the lower-order term. We extend $\nu$ to $\widehat\Omega$ so that
$\widehat{\nu}\in L_\infty(\widehat\Omega)$ and
$\widehat{\nu}(x)\ge \nu_\ominus>0$. In particular,
if $\nu=\text{const}$, then $\widehat{\nu}:=\nu$. Next, we define
$$
\widehat{\rho}_{\epsilon}^{\,2}(x):=
\begin{cases}
\rho^2(x), & x\in\Omega,\\[1mm]
\epsilon^{-1}, & x\in\omega=\widehat{\Omega}\setminus\overline\Omega
\end{cases}
\quad\text{and}\quad
\widehat f(x):=
\begin{cases}
f(x), & x\in\Omega,\\
0, & x\in\omega.
\end{cases}
$$
The extended problem $\wh\cP_1$ is to find $
\widehat{u}_\epsilon,\widehat{p}_\epsilon
$ such that
\begin{alignat}{2}
-\operatorname{Div}\sigma_\epsilon
+\widehat{\rho}_{\epsilon}^{\,2}\widehat{u}_\epsilon
&=
\widehat f-\nabla \widehat{p}_\epsilon
&&\quad \text{in } \widehat\Omega,
\label{ext-l2-mom}
\\
\sigma_\epsilon
&=
\widehat{\nu}\,\varepsilon(\widehat{u}_\epsilon)
&&\quad \text{in } \widehat\Omega,
\label{ext-l2-stress}
\\
\operatorname{div}\widehat{u}_\epsilon&=0
&&\quad \text{in } \widehat\Omega,
\label{ext-l2-div}
\\
\widehat{u}_\epsilon&=0
&&\quad \text{on } \widehat{\Gamma}.
\label{ext-l2-bnd}
\end{alignat}
A generalized solution of \eqref{ext-l2-mom}--\eqref{ext-l2-bnd} is a pair of functions
$\widehat{u}_\epsilon\in \mathring{S}^{1}(\widehat\Omega)$
and
$\widehat{p}_\epsilon\in \widetilde L_2(\widehat\Omega)$,
satisfying
\begin{equation}
\widehat a(\widehat{u}_\epsilon,\widehat{w})
=
\int\limits_{\widehat\Omega}
\bigl(\widehat f\cdot \widehat{w}+\widehat{p}_\epsilon\,\operatorname{div}\widehat{w}\bigr)\dd x
\qquad
\forall \widehat{w}\in \widehat V_0(\widehat\Omega):=H_0^1(\widehat\Omega,\mathbb R^d),
\label{ext-l2-var}
\end{equation}
where the extended bilinear form is defined by the relation
\[
\widehat a(\widehat{v},\widehat{w}):=
\int\limits_{\widehat\Omega}
\Bigl(
\widehat{\nu}\,\varepsilon(\widehat{v}):\varepsilon(\widehat{w})
+
\widehat{\rho}_{\epsilon}^{\,2}\,\widehat{v}\cdot \widehat{w}
\Bigr)\dd x.
\]
In  $\omega$, problem \eqref{ext-l2-mom}--\eqref{ext-l2-bnd} reduces to
\[
-\operatorname{Div}\bigl(\widehat{\nu}\,\varepsilon(\widehat{u}_\epsilon)\bigr)
+\epsilon^{-1}\widehat{u}_\epsilon
=
-\nabla \widehat{p}_\epsilon,
\qquad
\operatorname{div}\widehat{u}_\epsilon=0
\quad \text{in } \omega.
\]
\paragraph*{Extended problem $\wh\cP_2$.}
Here
\[
\widehat{\nu}_\epsilon(x):=
\begin{cases}
\nu(x), & x\in\Omega,\\[1mm]
\epsilon^{-1}, & x\in\omega,
\end{cases}
\qquad
\widehat{\rho}^{\,2}_\epsilon(x):=
\begin{cases}
\rho^2(x), & x\in\Omega,\\[1mm]
0, & x\in\omega
\end{cases}
\]
and the penalty enters the differential operator.

The extended problem $\wh\cP_2$ is to find $
\widehat{u}_\epsilon,\widehat{p}_\epsilon
$ such that
\begin{alignat}{2}
-\operatorname{Div}\sigma_\epsilon
+\widehat{\rho}_\epsilon^{\,2}\widehat{u}_\epsilon
&=
\widehat f-\nabla \widehat{p}_\epsilon
&&\quad \text{in } \widehat\Omega,
\label{ext-h1-mom}
\\
\sigma_\epsilon
&=
\widehat{\nu}_\epsilon\,\varepsilon(\widehat{u}_\epsilon)
&&\quad \text{in } \widehat\Omega,
\label{ext-h1-stress}
\\
\operatorname{div}\widehat{u}_\epsilon&=0
&&\quad \text{in } \widehat\Omega,
\label{ext-h1-div}
\\
\widehat{u}_\epsilon&=0
&&\quad \text{on } \widehat{\Gamma}.
\label{ext-h1-bnd}
\end{alignat}
In this case,
$
\widehat{u}_\epsilon\in \mathring{S}^{1}(\widehat\Omega)$ and
$
\widehat{p}_\epsilon\in \widetilde L_2(\widehat\Omega)$
satisfy (\ref{ext-l2-var}), where
\[
\widehat a(\widehat{v},\widehat{w}):=
\int\limits_{\widehat\Omega}
\Bigl(
\widehat{\nu}_\epsilon\,\varepsilon(\widehat{v}):\varepsilon(\widehat{w})
+
\widehat{\rho}_\epsilon^{\,2}\,\widehat{v}\cdot \widehat{w}
\Bigr)\dd x .
\]

\paragraph*{Extended problem $\wh\cP_3$.}
In this formulation, the penalty enters both the differential operator
and the lower-order term:
\[
\widehat{\nu}_\epsilon(x):=
\begin{cases}
\nu(x), & x\in\Omega,\\[1mm]
\epsilon^{-1}, & x\in\omega,
\end{cases}
\qquad
\widehat{\rho}_\epsilon^{\,2}(x):=
\begin{cases}
\rho^2(x), & x\in\Omega,\\[1mm]
\epsilon^{-1}, & x\in\omega.
\end{cases}
\]
The generalized solution of this problem is defined analogously to the case of Problem $\wh\cP_2$.

Convergence of the FDM approximation scheme $\wh\cP_1$  for the Stokes problem 
was studied in \cite{AngotBrinkman1999,ZhouL22018}. Under the assumptions $\nu=\widehat\nu=\text{const}>0$, $\rho=0$,
$\overline\Omega\subset\widehat\Omega$,
$\Gamma\in C^2$, and $f\in Y(\Omega)$, the following a priori error bounds were established
 in \cite{ZhouL22018}:%[Theorem 3.1]
\begin{equation}\label{conv-l2}
\begin{aligned}
\|\widehat u_\epsilon-u\|_{H^1(\widehat\Omega)}
+\|\widetilde p_\epsilon-p\|_\Omega
&\le C\epsilon^{1/4}\|f\|_\Omega,\\
\|\widehat u_\epsilon\|_\omega
&\le C\epsilon^{3/4}\|f\|_\Omega,\\
\|\widehat u_\epsilon-u\|_\Omega
&\le C\epsilon^{1/2}\|f\|_\Omega,
\end{aligned}
\end{equation}
where $u$ is extended by zero to $\omega$ and $\widetilde p_\epsilon\in\widetilde L_2(\Omega)$ is defined by
\begin{equation}
\label{mean}
\widetilde p_\epsilon:=\widehat p_\epsilon-\mean{\wh p_\epsilon}_\Omega,\quad\text{where}\;
\qquad
\mean{\wh p_\epsilon}_\Omega:=\frac1{|\Omega|}\int\limits_\Omega\widehat p_\epsilon\dd x.
\end{equation}
In \cite{AngotBrinkman1999},
$O(\epsilon^{1/4})$ bounds for the velocity error in $H^1(\widehat\Omega)$
and $O(\epsilon^{3/4})$ bounds for the velocity norm in $L_2(\omega)$
were also obtained.

Problem $\wh\cP_2$ was studied in
\cite{zhou2017}, where it was shown that
for $\nu=\text{const}$, $\rho=0$, $\Gamma\in C^2$, and $\overline\Omega\subset\widehat\Omega$
\begin{equation}\label{conv-h1}
\|\widehat u_\epsilon-u\|_{H^1(\Omega)}
+\|\widetilde p_\epsilon-p\|_\Omega
\le C\epsilon\|f\|_\Omega,\quad
\|\widehat u_\epsilon\|_{H^1(\omega)}
\le C\epsilon\|f\|_\Omega.
\end{equation}
%[Theorems 3.1--3.2]{zhou2017}
The proof uses Korn's inequality for functions
vanishing on a part of the boundary having positive $(d-1)$-dimensional measure.
Assume that in Problem $\wh\cP_2$ the domain $\omega$
has finitely many connected components with Lipschitz boundaries
and that each component has a boundary portion of positive
$(d-1)$-dimensional measure on $\widehat\Gamma$
(where the velocity is  zero).
Thus, any $\widehat w\in\widehat V_0(\widehat\Omega)$ satisfies the inequality
\[
 \|\widehat w\|_{H^1(\omega)}
 \le C_\omega\|\varepsilon(\widehat w)\|_\omega .
\]

For the mixed-penalty formulation of \cite{AngotBrinkman1999},
the assumptions $f\in Y(\Omega)$ and $\Gamma\in C^2$ 
yield the estimate
\begin{equation}\label{conv-mix}
\|\widehat u_\epsilon-u\|_{H^1(\widehat\Omega)}
\le C\epsilon\|f\|_\Omega.
\end{equation}% \cite[Theorem 4.3(ii)]

The FDM with finite element approximations was studied in \cite{ZhouL22018, zhou2017}.
Error estimates were derived for uniform triangular meshes and certain stabilized schemes
with $P^1/P^1$ elements.
%\cite[Theorem 4.5]{ZhouL22018}, \cite[Theorem 4.8]{zhou2017}
It was shown that for $d=2$, constant $\nu$, $\rho=0$,
a rectangular domain $\widehat\Omega$ such that $\overline\Omega\subset\widehat\Omega$,
$\Gamma\in C^2$, and $f\in H^1(\Omega,\mathbb R^2)$, the following estimates hold
\begin{equation}\label{conv-fem}
\begin{aligned}
\|\widehat v_{\epsilon,h}-u\|_{H^1(\Omega)}
+\|\widetilde p_{\epsilon,h}-p\|_\Omega
&\le C\bigl(h^{1/2}+\epsilon^{1/4}\bigr),
&&\text{Problem $\wh\cP_1$,\;\cite{ZhouL22018}},\\
\|\widehat v_{\epsilon,h}-u\|_{H^1(\Omega)}
+\|\widetilde p_{\epsilon,h}-p\|_\Omega
&\le C\bigl(h^{1/2}+\epsilon^{1/2}\bigr),
&&\text{Problem $\wh\cP_2$,\;\cite{ zhou2017}},
\end{aligned}
\end{equation}
Here $h$ denotes the maximum diameter of a mesh element, $\widehat v_{\epsilon,h}$ is the discrete 
velocity and $\widetilde p_{\epsilon,h}$ is the discrete pressure with its 
mean over $\Omega$ subtracted.  Choosing $\epsilon=h^2$ in the first estimate and $\epsilon=h$ in the second one
gives the overall convergence rate $O(h^{1/2})$.
For the norm $\|\widehat v_{\epsilon,h}-u\|_\Omega$, the corresponding error bounds are
$O(h+\epsilon^{1/2})$ and $O(h+\epsilon)$, respectively, so that the overall convergence rates are better.

\begin{remark}
Convergence results for  Problems $\wh\cP_1$, $\wh\cP_2$, 
and $\wh\cP_3$ can be established by similar arguments.
For Problem $\wh\cP_2$, the above assumption on the components of $\omega$ is
needed to apply Korn's inequality.

For $0<\epsilon\le1$, the viscosity in all three problems
is bounded below by $\min\{\nu_\ominus,1\}$.
Since the term involving $\widehat\rho_\epsilon^{\,2}$
is nonnegative, Korn's inequality implies that $\widehat a$
is coercive on $\widehat V_0(\widehat\Omega)$ uniformly
in $\epsilon$.
This gives a priori bounds independent of $\epsilon$.
Following the argument in \cite{AngotBrinkman1999}, consider any
sequence $\epsilon_n\to0$. The a priori bounds
and the reflexivity of $H^1(\widehat\Omega)$
give a subsequence of $\widehat u_{\epsilon_n}$ that converges weakly in
$H^1(\widehat\Omega)$.
Its weak limit belongs to $\mathring{S}^{1}(\widehat\Omega)$, and the bound on the penalty term shows that it vanishes in $\omega$. The result on extension by zero in \cite[Ch.~I, Theorem~1.2, part~2]{GiraultRaviart1986} implies that its restriction to $\Omega$ belongs to $V_0(\Omega)$.
Taking functions in $\mathring{S}^{1}(\Omega)$, extended by zero to $\omega$, as test functions in the extended problem and passing to the limit yields the variational identity of the original problem.
By uniqueness, the weak limit is $u$ extended by zero to $\omega$.
Taking $\widehat w=\widehat u_{\epsilon_n}-u$ as a test function in the extended problem and using weak convergence and the uniform coercivity of $\widehat a$, we obtain strong convergence of the velocity in $H^1(\widehat\Omega)$.
Since the sequence $\epsilon_n\to0$ was arbitrary and the limit is unique,
the velocity converges strongly as $\epsilon\to0$.
The LBB condition \cite{Brezzi,LadSol} gives convergence of the pressure, so that
\begin{equation}\label{conv-qual}
\|\widehat u_\epsilon-u\|_{H^1(\widehat\Omega)}
+\|\widetilde p_\epsilon-p\|_\Omega\longrightarrow0
\qquad\text{as }\epsilon\to0.
\end{equation}

To obtain convergence rates for all three problems, we assume that $\omega$ has finitely many connected components with Lipschitz boundaries.
For Problem $\wh\cP_1$, it suffices to assume the existence 
of $g\in L_2(\Gamma_\omega,\mathbb R^d)$, 
$\Gamma_\omega=\Gamma\setminus\widehat\Gamma$, such that
\begin{equation}\label{conv-bnd}
a(u,\widehat w)-(p,\operatorname{div}\widehat w)_\Omega
=(f,\widehat w)_\Omega+\int\limits_{\Gamma_\omega}g\cdot\widehat w\dd s,
\qquad\forall\widehat w\in\widehat V_0(\widehat\Omega).
\end{equation}
The integral over $\Gamma_\omega$ arises from integration by parts. For example, if
$\sigma\in H^1(\Omega,\mathbb M_s^{d\times d})$ and $p\in H^1(\Omega)$, then
$g=(\sigma-p\mathbb I)n_\Omega$, where $\mathbb I$ is the identity tensor
and $n_\Omega$ is the outward normal to $\Omega$.
We obtain
\begin{equation}\label{conv-quant-l2}
\begin{aligned}
\|\widehat u_\epsilon-u\|_{H^1(\widehat\Omega)}
+\|\widetilde p_\epsilon-p\|_\Omega
&\le C\epsilon^{1/4}\|g\|_{L_2(\Gamma_\omega)},\\
\|\widehat u_\epsilon\|_\omega
&\le C\epsilon^{3/4}\|g\|_{L_2(\Gamma_\omega)}.
\end{aligned}
\end{equation}
For $\Gamma\in C^2$ and
$\nu\in W^{1,q}(\Omega)$, $q>d$, estimates in \cite[Theorem~2 and Lemma~4]{AbelsTerasawa2009} and the trace theorem give
\[
\|g\|_{L_2(\Gamma_\omega)}\le C_0\|f\|_\Omega
\qquad\forall f\in Y(\Omega),
\]
where $C_0$ is independent of $f$.
Consider the auxiliary problem \eqref{st-mom}--\eqref{st-bnd}
with right-hand side $e:=\widehat u_\epsilon-u$ in place of $f$.
Applying \eqref{conv-bnd} to its solution
and using the variational identities yields a bound for $\|e\|_\Omega$
in terms of $\|\widehat u_\epsilon\|_{L_2(\Gamma_\omega)}$.
The trace inequality and \eqref{conv-quant-l2} then give
\[
\|e\|_\Omega\le C\epsilon^{1/2}\|f\|_\Omega,
\]
where $C$ is independent of $f$ and $\epsilon$.

For Problems $\wh\cP_2$ and $\wh\cP_3$, the argument in \cite{zhou2017} gives
\begin{equation}\label{conv-quant-h1}
\begin{aligned}
\|\widehat u_\epsilon-u\|_{H^1(\widehat\Omega)}
+\|\widetilde p_\epsilon-p\|_\Omega
&\le C\epsilon\|f\|_\Omega,\\
\|\widehat u_\epsilon\|_{H^1(\omega)}
&\le C\epsilon\|f\|_\Omega.
\end{aligned}
\end{equation}
To derive these estimates, we use the following property:
\[
\begin{gathered}
\exists\,C_1>0\quad
\forall\,\widehat v\in\mathring{S}^{1}(\widehat\Omega)\quad
\exists\,\widehat z\in\mathring{S}^{1}(\widehat\Omega):\\
\widehat z=\widehat v\ \text{in }\omega,
\qquad
\|\widehat z\|_{H^1(\widehat\Omega)}
\le C_1\|\widehat v\|_{H^1(\omega)}.
\end{gathered}
\]
The constant $C_1$ depends on $\Omega,\widehat{\Omega}$. To construct $\widehat z$, extend $\widehat v$ by zero outside $\widehat\Omega$.
The trace theorem \cite[Ch.~I, Theorem~1.5]{GiraultRaviart1986} bounds the $H^{1/2}(\Gamma)$ norm of the trace by a constant times $\|\widehat v\|_{H^1(\omega)}$.
Since $\widehat v$ is solenoidal in $\Omega$, its total flux across $\Gamma$ is zero.
By \cite[Ch.~I, Lemma~2.2, (2.12)]{GiraultRaviart1986}, we can choose a solenoidal field in $\Omega$ with the same trace as $\widehat v$ on $\Gamma$ and with $H^1(\Omega)$ norm bounded by a constant times $\|\widehat v\|_{H^{1/2}(\Gamma)}$.
We set $\widehat z$ equal to this field in $\Omega$ and to $\widehat v$ in $\omega$.
Then $\widehat z$ is solenoidal, has zero trace on $\widehat\Gamma$, and satisfies the stated bound.
The density result in \cite[Ch.~I, Corollary~2.5]{GiraultRaviart1986} gives $\widehat z\in\mathring{S}^{1}(\widehat\Omega)$.

For fixed $\epsilon$, convergence of a stable mixed scheme as $h\to0$
follows from \cite{Brezzi,GiraultRaviart1986}.
For the $P^2/P^1$ pair, we follow the analysis in \cite{ZhouL22018},
using the construction in \cite[Theorem~5.1]{Chen2014} and estimating
the interpolation error near $\Gamma$ separately.
For Problem $\wh\cP_1$, assume $d=2$ and let $\widehat\Omega$ be a fixed polygonal domain.
If $\overline\Omega\subset\widehat\Omega$, $\Gamma\in C^2$, $u\in H^2(\Omega,\mathbb R^2)$,
and $p\in H^1(\Omega)$, we obtain
\begin{equation}\label{conv-fem-p2p1}
\|\widehat v_{\epsilon,h}-u\|_{H^1(\widehat\Omega)}
+\|\widetilde p_{\epsilon,h}-p\|_\Omega
\le C\bigl(h^{1/2}+\epsilon^{1/4}\bigr),
\qquad h^2\le k\epsilon.
\end{equation}
All mesh triangles have comparable diameters, and their angles
are bounded below by a positive constant independent of $h$.
The constant $k$ is fixed, and $C$ is independent of $h$ and $\epsilon$.
\end{remark}

%%%%%%%%%%%%%%%%%%%%%%%%%%%%%%%
\section{Functional a posteriori estimates for the Stokes problem}
Let $v ~\in~ V_{0}(\Omega)$, $q \in \widetilde{L}_{2}(\Omega)$,
and $\tau \in H(\Omega, \operatorname{Div})$ approximate $u$, $p$, and $\sigma$, respectively. The functions
\begin{equation}
\label{err}
e_{u} := v - u,\quad e_{\sigma} := \tau - \sigma\quad\text{and}\quad e_p:=q-p
\end{equation}
are the deviations from the exact velocity, stress, and pressure.
If $v$ and $\tau$ are computed numerically, then $e_{u}$ and $e_{\sigma}$ are the corresponding numerical errors.

As noted in the Introduction, the analysis of FDM approximations 
requires the most general estimates, the application of which does not necessitate any 
additional conditions regarding the properties of the approximations or the solution itself.
Such estimates are derived by methods of the theory of differential equations and functional analysis 
and are called {\em a posteriori estimates of the functional type}. They are valid for any approximation
in the functional class that contains the respective generalized solution and are free of mesh-dependent constants. 
For the Stokes problem, first a posteriori estimates of this type were 
derived in \cite{Repin2002} (see also \cite[Ch.~6]{RepinGruyter}). In the simplest case,
for the Stokes problem written in the form
\begin{eqnarray}
\label{stnabla1}
&&\Dvg\bar\sigma+f=0\qquad\text{in}\;\Omega,\\
\label{stnabla2}
&&\bar\sigma=\nu\nabla u-p{\mathbb I},\\
\label{stnabla3}
&&\dvg u=0
\end{eqnarray}
such an estimate reads as follows: 
\begin{equation}
\nu\|\nabla e_u\|\,\leq
 \left\|\eta\!+\!q{\mathbb I}\!-\!{\nu}\nabla v \right\|+
 C_{F\Omega}\|\Dvg\eta \!+\!f\|+2\nu{\rm L}_\Omega\|\dvg v\|.
\label{apostsim}
\end{equation}
In (\ref{apostsim}),
$\eta \in H(\Omega,\Dvg)$ is an approximation of the full stress field $\bar\sigma$,
$q\in \widetilde L_2(\Omega)$ is an approximation of the pressure field $p$, $C_{F\Omega}$ 
is a constant in the Friedrichs inequality $\|w\|\leq C_{F\Omega}\|\nabla w\|$ for any
 $w\in V_0(\Omega)$, and ${\rm L}_\Omega$
 is a constant in (\ref{LOmega}). Three norms in the right hand side measure errors in the
 relations (\ref{stnabla1}),  (\ref{stnabla2}),  and (\ref{stnabla3}) that
 form the Stokes system. They are directly computable and, therefore, provide computable
 bound for the error norm $\|\nabla e_u\|$.
Certainly, analysis of FDM errors related to the velocity  can  be performed based on this estimate.
However, we wish to study all errors in (\ref{err}) and, therefore,  use
 below  a more general error measure
\[
{|\!|\!|}e_u,e_\sigma{|\!|\!|}_\Omega := \left(\NT e_u\NT^2_a+
\|e_\sigma\|_{\nu^{-1},\Omega}^2 
+ \int\limits_{\Omega} \rho^2 |e_u|^2\dd x,
\right)^{1/2}.
\]
where  $\NT e_u\NT^2_a:=a(e_u,e_u)$ so that velocity errors are estimated in terms of a somewhat different norm.
Combined error norm  ${|\!|\!|}e_u,e_\sigma{|\!|\!|}_\Omega $
measures deviations of $v$ and $\tau$
from the corresponding exact fields.  Errors in terms of the pressure function are considered later.

Let  $\vo\in\mathring{S}^{1}(\Omega)$ and
$\eo := v - \vo$.
 In \cite{Repin2025},  it was proved that for any
$v \in V_{0}(\Omega)$, $\vo\in\mathring{S}^{1}(\Omega)$,
$\tau \in H(\Omega, \operatorname{Div})$,
and
$\psi \in H^{1}(\Omega)$
it holds
\begin{equation}
{|\!|\!|}e_u,e_\sigma{|\!|\!|}^2_\Omega
=
\|\mathcal{R}_2(v,\tau)\|_{\nu^{-1},\Omega}^2
+
\mathcal{L}(v,\tau,e_u,e_\sigma,\eo),
\label{err-main}
\end{equation}
where 
\begin{multline*}
\mathcal{L}(v,\tau,e_u,e_\sigma,\eo)
:=
2 \int\limits_{\Omega}
\mathcal{R}_1(v,\tau,\psi)\cdot (\eo-e_u)\dd x
+
2 \int\limits_{\Omega}
\bigl(
e_\sigma : \varepsilon(\eo)
+
\rho^2 e_u \cdot \eo
\bigr)\dd x,
\end{multline*}
\[
\mathcal{R}_1(v,\tau,\psi)
:=
\operatorname{Div}\tau + f - \rho^2 v - \nabla \psi
\qquad\text{and}\qquad
\mathcal{R}_2(v,\tau)
:=
\tau - \nu \varepsilon(v).
\]
The quantities $\mathcal{R}_1(v,\tau,\psi)$ and $\mathcal{R}_2(v,\tau)$ depend on known functions and, therefore,
they are directly computable. The integrals in $\mathcal{L}(v,\tau,e_u,e_\sigma,\eo)$ contain unknown functions
$e_u$ and $e_\sigma$. However, the measure ${|\!|\!|}e_u,e_\sigma{|\!|\!|}^2_\Omega$ has the same quantities squared,
so that the integrals can be easily estimated via the respective terms of the measure.
Also, (\ref{err-main}) includes the function $\vo$. We are free to choose $\vo$. In particular, we can set
$\vo=\Pi_S v$, where
$
\Pi_S : V_0(\Omega) \to \mathring{S}^{1}(\Omega)$ is defined as the projection operator
\begin{equation}\label{proj-min}
\Pi_S v:=\operatorname*{arg\,min}_{\wo\in\mathring S^1(\Omega)}
\NT v-\wo\NT_a,\qquad v\in V_0(\Omega).
\end{equation}
This choice was discussed in several publications (see \cite{RepinGruyter,Repin2015,Repin2017})
and in Section \ref{nonsolenoidal}.
However, the choice of orthogonal projector  is not strictly necessary, since $\vo$ can be defined as a divergence-free field close
to $v$ (e.g., $\vo$ can be constructed by some postprocessing procedure that generates a solenoidal field
close to the computed one). In this case, the integral $\int\limits_{\Omega}\mathcal{R}_1(v,\tau,\psi)\cdot \eo\dd x$
can be computed directly instead of using the estimate, which usually generates an overestimation.

For our purposes it is convenient to rewrite
\eqref{err-main} as follows:
\begin{multline}
\|e_\sigma - \nu \varepsilon(\eo)\|_{\nu^{-1},\Omega}^2
+ \|\rho(e_u - \eo)\|^2_\Omega
+ \NT e_u \NT_a^2
\\
=
\|\mathcal{R}_2(v,\tau)\|_{\nu^{-1},\Omega}^2
+ 2 \int\limits_{\Omega} \mathcal{R}_1(v,\tau,\psi)\cdot(\eo-e_u)\dd x
+ \NT \eo \NT_a^2.
\label{err-proj}
\end{multline}
If $\rho>0$ a.e. in $\Omega$ and
$\rho^{-1}\mathcal R_1(v,\tau,\psi)\in Y(\Omega)$,
then \eqref{err-proj} takes the form
\begin{multline}
\label{err-sq}
\|e_\sigma - \nu \varepsilon(\eo)\|_{\nu^{-1},\Omega}^2
+ \|\rho(e_u - \eo) + \rho^{-1}\mathcal{R}_1(v,\tau,\psi)\|^2_\Omega
+ \NT e_u \NT_a^2
\\=
\|\mathcal{R}_2(v,\tau)\|_{\nu^{-1},\Omega}^2
+ \|\rho^{-1}\mathcal{R}_1(v,\tau,\psi)\|^2_\Omega
+ \NT \eo \NT_a^2.
\end{multline}
If $\vo$ is defined as a certain divergence-free field close to $v$, then the
right-hand side of (\ref{err-sq}) is directly computable.

Henceforth, identities \eqref{err-proj} and \eqref{err-sq} are used to derive a posteriori
error estimates for  approximations computed by the FDM.

%%%%%%%%%%%%%%%%%%%%%%%%%%%%%%%%%%%%%%%%%%%%%

\section{Error of the FDM}
First, we estimate errors that arise due to the difference between $\wh\Omega$ and $\Omega$.
Solutions of extended Problems $\wh\cP_1$, $\wh\cP_2$ or $\wh\cP_3$ are treated as approximations in \eqref{err}.
Then, $\NT \widehat{u}_\epsilon-u\NT_a$ is the corresponding error associated with the velocity.

Since the bilinear forms $a$ and $\widehat a$ agree on test functions in $\mathring S^1(\Omega)$
and \mbox{$f=\widehat f$ in $\Omega$}, the following identity holds:
\begin{equation}
    a(\widehat{u}_\epsilon-u,u-\wo)=0\qquad \wo\in\mathring S^1(\Omega).
\label{fdm_orth}
\end{equation}
From \eqref{fdm_orth} it follows that
\begin{equation}
{|\!|\!|}\widehat{u}_\epsilon-u{|\!|\!|}_{a}^{2}
+
{|\!|\!|}u-\wo{|\!|\!|}_{a}^{2}=
{|\!|\!|}\widehat{u}_\epsilon-\wo{|\!|\!|}_{a}^{2},
\label{fdm_pyth}
\end{equation}
where the first norm is the modelling error
$E(\widehat{u}_\epsilon)$ caused by the change
in domain geometry. Thus,
\begin{equation}
\label{errMFO}
 E(\widehat{u}_\epsilon):={|\!|\!|} \widehat{u}_\epsilon-u {|\!|\!|}_{a}\leq\,{|\!|\!|} \widehat{u}_\epsilon-\wo{|\!|\!|}_{a}\qquad
\forall \wo\in\mathring S^1(\Omega).
\end{equation}
Relation \eqref{errMFO} shows that the error in the norm
$\NT\cdot\NT_a$ is determined by the distance from $\widehat{u}_\epsilon$ to $\mathring S^1(\Omega)$.

Let $\widehat{v}_\epsilon\in \widehat V_0(\widehat\Omega)$. The set
\[
 K(\widehat{v}_\epsilon):=\bigl\{\varphi\in V(\Omega)\;, 
 \varphi=-\widehat{v}_\epsilon\;\text{on}\;\Gamma\bigr\}
\]
contains correction functions for which $\wh v_\epsilon+\varphi\in V_0(\Omega)$. Then
$$\pi_\varphi:\widehat V_0(\widehat\Omega)\rightarrow V_0(\Omega),
$$ 
where
 $
 \pi_{\varphi}\, \widehat{v}_\epsilon:=\widehat{v}_\epsilon+\varphi
 $
 is the correction operator.
\begin{theorem}
The modelling error of the fictitious domain method satisfies the relation
\begin{equation}
 \label{ModErr}
   E(\widehat{u}_\epsilon)=
 \inf\limits_{\varphi\in K(\widehat{u}_\epsilon)} \Bigl\{{|\!|\!|}\varphi{|\!|\!|}_{a}+\mathrm{d}_\Omega \mathrm{L}_\Omega\|{\rm div} \varphi\|_\Omega\Bigr\},
 \end{equation}
where $\mathrm{d}_\Omega=\sqrt{\nu_\oplus+\rho_\oplus^2 C_\Omega^2}$,
$C_\Omega$ is a constant in (\ref{KP}), and
 $\mathrm{L}_\Omega$ is a constant in (\ref{LOmega}).
\end{theorem}
\begin{proof}
For an arbitrary $\wo\in\mathring S^1(\Omega)$, \eqref{errMFO} gives
\begin{equation*}
\begin{aligned}
{|\!|\!|} \widehat{u}_\epsilon-u {|\!|\!|}_{a}
&\le
{|\!|\!|} \widehat{u}_\epsilon-\wo{|\!|\!|}_{a}
=
{|\!|\!|}\widehat{u}_\epsilon-\pi_\varphi\widehat{u}_\epsilon
+\pi_\varphi\widehat{u}_\epsilon-\wo{|\!|\!|}_{a}\\
&\leq
{|\!|\!|} \varphi{|\!|\!|}_{a}+ 
{|\!|\!|}\pi_\varphi\widehat{u}_\epsilon -\wo {|\!|\!|}_{a}\\
&\leq {|\!|\!|} \varphi{|\!|\!|}_{a}
+\mathrm{d}_\Omega\|\varepsilon(\pi_\varphi\widehat{u}_\epsilon -\wo )\|_\Omega,
\end{aligned}
\end{equation*}
 where
$C_\Omega$ is the constant in the inequality
\begin{equation}\label{KP}
    \|w\|_\Omega\leq C_\Omega \|\varepsilon(w)\|_\Omega\quad w\in V_0(\Omega),
\end{equation}
which follows from Korn's and Friedrichs' inequalities.
The bound holds for any $\wo~\in~\mathring S^1(\Omega)$. Therefore,
\[
{|\!|\!|}\widehat{u}_\epsilon-u{|\!|\!|}_a
\leq {|\!|\!|}\varphi{|\!|\!|}_a
+\mathrm{d}_\Omega\inf\limits_{\wo\in\mathring S^1(\Omega)}
\|\varepsilon(\pi_\varphi\widehat{u}_\epsilon-\wo)\|_\Omega.
\]
Since
$\pi_\varphi\widehat{u}_\epsilon -\wo\in V_0(\Omega)$, we can apply
known estimates for projection onto the space
of solenoidal fields (see \cite{RepinGruyter,Repin2017}) to obtain
\begin{equation}
\label{LOmega}
\inf\limits_{\wo\in\mathring S^1(\Omega)}\|\varepsilon(\pi_\varphi\widehat{u}_\epsilon -\wo )\|_\Omega\leq
 {\rm L}_\Omega\|{\rm div} \pi_\varphi\widehat{u}_\epsilon \|_\Omega={\rm L}_\Omega\|{\rm div} \varphi \|_\Omega,
\end{equation}
where $\mathrm{L}_\Omega=\kappa_\Omega^{-1}$
and $\kappa_\Omega$ is the constant in the inf--sup (LBB) condition
(e.g., see \cite{Brezzi,LadSol})
\begin{equation}\label{lbb}
\inf_{\substack{p\in\widetilde L_2(\Omega)\\ p \neq 0}}
\sup_{\substack{w\in V_0(\Omega)\\ w \neq 0}}
\dfrac{\int\limits_\Omega p\operatorname{div}w\dd x}
{\|p\|_\Omega\|\varepsilon( w)\|_\Omega}:=\kappa_\Omega>0.
\end{equation} 
Using \eqref{LOmega}, we obtain 
\begin{equation}\label{ErModGen_3}
{|\!|\!|}u- \widehat{u}_\epsilon{|\!|\!|}_{a}
\le
{|\!|\!|}\varphi{|\!|\!|}_{a}+
\mathrm{d}_\Omega \mathrm{L}_\Omega\|{\rm div} \varphi \|_\Omega \qquad\forall\varphi\in K(\widehat{u}_\epsilon).
\end{equation}
Notice that for $\varphi=u-\widehat{u}_\epsilon\in K(\widehat{u}_\epsilon)$
we have ${\rm div}\varphi=0$, and \eqref{ErModGen_3} holds with equality.
This fact proves \eqref{ModErr} and completes the proof.
\end{proof}

 %%%%%%%%%%%%%%%%%%%%%%%%%%%%%%%%%%%
\medskip
Estimates of the pressure error $e_p$ were also derived in \cite{Repin2025}.
They follow from the identity
\begin{equation}
\label{p-id}
\|e_p\|_\Omega^2
={\mathrm a}(e_u,\bar w)+\IntO \res_1(v,\tau,\psi)\cdot\bar w\dd x
+\IntO \bigl(\tau-\nu\varepsilon(v)+(q-\psi)\mathbb I\bigr):\varepsilon(\bar w)\dd x,
\end{equation}
where $\psi$ is an arbitrary function in $H^1(\Omega)$,
$\mathbb I$ is the identity tensor, and $\bar w\in V_0$ satisfies the conditions\footnote{The existence of 
a function $\bar w$ satisfying (\ref{p-div}) follows from the well-known stability lemma, which reads
(see \cite{LadSol}):
for every
$g\in L^2(\Omega)$ with $\int\limits_\Omega g\dd x=0$,
there exists $w_g~\in~ V_0(\Omega)$ such that
\begin{equation*}
%\label{inqLom}
{\rm div} w_g=g\quad\text{and}\quad\|\varepsilon(w_g)\|_\Omega\leq
 {\rm L}_\Omega \|g\|_\Omega,
\end{equation*}
which is an equivalent formulation of \eqref{lbb}.
}
\begin{equation}
\label{p-div}
{\rm div} \bar w=e_p,\quad\text{and}\quad
\|\varepsilon(\bar w)\|_\Omega\leq {\rm L}_\Omega\|e_p\|_\Omega.
\end{equation}
It is clear that ${\mathrm a}( \bar w, \bar w)\leq {\rm d}^2_\Omega{\rm L}^2_\Omega\|e_p\|_\Omega^2$.
If $q\in H^1$, setting $\psi=q$ yields
\begin{equation}
\label{p-id-q}
\|e_p\|_\Omega^2
={\mathrm a}(e_u, \bar w)+\IntO \left(\res_1(v,\tau,q)\cdot \bar w +
(\tau-\nu \varepsilon (v)) : \varepsilon( \bar w)\right)\dd x.
\end{equation}

Identities \eqref{p-id} and \eqref{p-id-q} can be used to analyze
the FDM errors in terms of the pressure function. Set (cf. (\ref{mean}))
\[
\begin{gathered}
v=\pi_\varphi\widehat u_\epsilon
=\widehat u_\epsilon+\varphi,
\qquad
\tau=\widehat\sigma_\epsilon-\widetilde p_\epsilon\mathbb I,\\
q=\widetilde p_\epsilon,\qquad \psi=0,
\end{gathered}
\]
where $\widehat\sigma_\epsilon=\nu\varepsilon(\widehat u_\epsilon)$.
Then $e_p=\widetilde p_\epsilon-p$ has zero mean over $\Omega$,
so that there exists $\bar w\in V_0(\Omega)$ satisfying \eqref{p-div}. 
Since $\nabla\widetilde p_\epsilon=\nabla\widehat p_\epsilon$, we have
\[
\begin{aligned}
\mathcal R_1(v,\tau,\psi)
&= \operatorname{Div}\bigl(\widehat\sigma_\epsilon-\widetilde p_\epsilon\mathbb I\bigr)
   +f-\rho^2\pi_\varphi\widehat u_\epsilon
   = -\rho^2\varphi,\\[1mm]
\tau-\nu\varepsilon(v)+(q-\psi)\mathbb I
&= -\nu\varepsilon(\varphi).
\end{aligned}
\]
Hence \eqref{p-id} implies the estimate
\begin{equation*}
\begin{aligned}
\|\widetilde p_\epsilon-p\|_\Omega^2
&={\mathrm a}(e_u,\bar w)
-\int\limits_\Omega\bigl(\rho^2\varphi\cdot\bar w
+\nu\varepsilon(\varphi):\varepsilon(\bar w)\bigr)\dd x\\
&={\mathrm a}(e_u-\varphi,\bar w)
={\mathrm a}(\widehat u_\epsilon-u,\bar w)\\
&\leq\NT\widehat u_\epsilon-u\NT_a\NT\bar w\NT_a
\leq {\mathrm d}_\Omega{\mathrm L}_\Omega
\NT\widehat u_\epsilon-u\NT_a
\|\widetilde p_\epsilon-p\|_\Omega.
\end{aligned}
\end{equation*}
We conclude that
\begin{equation}
\label{pressure}
\|\widetilde p_\epsilon-p\|_\Omega
\leq {\mathrm d}_\Omega{\mathrm L}_\Omega
\NT\widehat u_\epsilon-u\NT_a.
\end{equation}
Combining (\ref{pressure}) with \eqref{ErModGen_3}, we arrive at the estimate
\begin{equation}
\label{p-fdm}
\begin{aligned}
\|\widehat p_\epsilon-p\|_\Omega^2
&=\|\widetilde p_\epsilon-p\|_\Omega^2
+|\Omega|\,|\mean{\wh p_\epsilon}_\Omega|^2\\
&\leq {\mathrm d}_\Omega^2{\mathrm L}_\Omega^2
\NT\widehat u_\epsilon-u\NT_a^2
+|\Omega|\,|\mean{\wh p_\epsilon}_\Omega|^2\\
&\leq {\mathrm d}_\Omega^2{\mathrm L}_\Omega^2
\Bigl(\NT\varphi\NT_a
+{\mathrm d}_\Omega{\mathrm L}_\Omega\|\operatorname{div}\varphi\|_\Omega\Bigr)^2
+|\Omega|\,|\mean{\wh p_\epsilon}_\Omega|^2
\end{aligned}
\end{equation}
whose right-hand side does not contain $u$ and depends only on $\wh p_\epsilon$ and correction function $\varphi$.
\medskip

Thus, we see that the modelling error
caused by replacing the original Problem $\cP$ by an extended Problem $\wh\cP$ satisfies
 \eqref{ModErr} and \eqref{p-fdm}
\footnote{
If $K(\widehat{u}_\epsilon)$ is restricted to
$
K^{\mathrm{sol}}(\widehat{u}_\epsilon):=
\{\varphi\in K(\widehat{u}_\epsilon)\;,\ \operatorname{div}\varphi=0\},
 $
the error takes the same form as for the
diffusion problem (see \cite{ReSabook,KoRe2026}):
$
 E(\widehat{u}_\epsilon)=
 \inf\limits_{\varphi\in K^{\mathrm{sol}}(\widehat{u}_\epsilon)} {|\!|\!|}\varphi{|\!|\!|}_{a}.
 $
}.
However, practical use of these relations is complicated by the fact that the boundary values of $\wh u_\eps$
are unknown and, therefore, \eqref{ModErr}
cannot be used to compute the FDM error directly.
In real life computations, we have an approximation $\wh v_\eps$ instead of $\wh u_\eps$.
We will modify the error bounds using this approximation.

Let $\pi:\widehat V_0(\widehat\Omega)\rightarrow V_0(\Omega)$ be a bounded, continuous
operator that maps functions defined
on $\widehat{\Omega}$ to $V_0(\Omega)$ (the operator $\pi_\varphi$ introduced above is one such possible operator).
Starting from \eqref{errMFO}, we obtain
\[
{|\!|\!|} \widehat{u}_\epsilon-u {|\!|\!|}_{a} \leq 
{|\!|\!|} \widehat{u}_\epsilon-\wo {|\!|\!|}_{a} 
\le
{|\!|\!|} v-\widehat{u}_\epsilon {|\!|\!|}_{a} +{|\!|\!|} v-\wo{|\!|\!|}_{a}\quad\forall v\in V_0(\Omega).
\]
Let $\widehat{v}_\epsilon\in \widehat V_0(\widehat\Omega)$ approximate $\widehat{u}_\epsilon$.
Then $\widehat{e}:=\widehat{u}_\epsilon-\widehat{v}_\epsilon$ is the approximation error for the extended problem.
Taking $v=\pi \widehat{v}_\epsilon$ and $\wo=\Pi_S(\pi \widehat{v}_\epsilon)$ yields
\[
{|\!|\!|} \widehat{u}_\epsilon-u {|\!|\!|}_{a} 
\le
{|\!|\!|} \pi \widehat{v}_\epsilon-\widehat{u}_\epsilon {|\!|\!|}_{a} +
{|\!|\!|} \pi \widehat{v}_\epsilon-\Pi_S(\pi \widehat{v}_\epsilon){|\!|\!|}_{a}.
\]
We thus obtain a more general FDM error bound
\begin{equation}
\label{ErModGen}
{|\!|\!|}u- \widehat{u}_\epsilon{|\!|\!|}_{a}
\le
{|\!|\!|} \widehat v_\epsilon-\widehat u_\epsilon{|\!|\!|}_{a}+{|\!|\!|}\pi \widehat{v}_\epsilon-\widehat{v}_\epsilon{|\!|\!|}_{a}
+{|\!|\!|} \pi \widehat{v}_\epsilon-\Pi_S(\pi \widehat{v}_\epsilon) {|\!|\!|}_{a}.
\end{equation}
The right-hand side of \eqref{ErModGen} depends on the choice of $\wh v_\epsilon$ and contains three terms.
The first term ${|\!|\!|} \widehat v_\epsilon-\widehat u_\epsilon{|\!|\!|}_{a}={|\!|\!|} \widehat e{|\!|\!|}_{a}$
can be bounded using existing a posteriori estimates (see (\ref{apostsim}) and (42) or (43) in \cite{Repin2025}).
The term $\NT \pi \widehat{v}_\epsilon-\widehat{v}_\epsilon\NT_a$ is directly computable.
If the constant $\mathrm{L}_\Omega$ in \eqref{LOmega} is known, we can also bound
the last term in \eqref{ErModGen}. Thus, we find that
\begin{equation}\label{ErModGen_2}
{|\!|\!|}u- \widehat{u}_\epsilon{|\!|\!|}_{a}
\le
{|\!|\!|} \widehat{e}{|\!|\!|}_{a}+{|\!|\!|}\pi \widehat{v}_\epsilon-\widehat{v}_\epsilon{|\!|\!|}_{a}+\mathrm{d}_\Omega \mathrm{L}_\Omega\|\operatorname{div}(\pi \widehat{v}_\epsilon)\|_\Omega.
\end{equation}
In particular, if
$\pi=\pi_\varphi$, then \eqref{ErModGen_2} reads
\begin{equation}
\label{ErModGen_3_gen}
{|\!|\!|}u- \widehat{u}_\epsilon{|\!|\!|}_{a}
\le
{|\!|\!|} \widehat{e}{|\!|\!|}_{a}+{|\!|\!|}\varphi{|\!|\!|}_{a}+\mathrm{d}_\Omega \mathrm{L}_\Omega\|\operatorname{div}(\widehat{v}_\epsilon+\varphi)\|_\Omega.
\end{equation}
%%%%%%%%%%%%%%%%%%%%%%%%%
\section{Errors of FDM approximations}\label{sec:approximation}
For now, we assume that $\rho>0$ a.e. and that
$\rho^{-1}\mathcal R_1(v,\widehat\tau_\epsilon,\widehat q_\epsilon)
\in Y(\Omega)$. The second assumption holds, in particular, if $\rho\ge\rho_\ominus>0$.
The case $\rho\ge0$ is studied separately later.

Let $\widehat v_\epsilon$ be an approximate solution of Problems $\wh\cP_1$, $\wh\cP_2$, or $\wh\cP_3$
and
 $\widehat\tau_\epsilon\in H(\widehat\Omega,\operatorname{Div})$ and $\widehat q_\epsilon\in H^1(\widehat\Omega)$
be approximations of the stress and pressure fields on $\widehat\Omega$.
We use the same notation for their restrictions to $\Omega$, which belong to $H(\Omega,\operatorname{Div})$ and $H^1(\Omega)$, respectively.
In general, $\widehat v_\epsilon$ does not satisfy the boundary conditions 
of the original problem \eqref{st-mom}--\eqref{st-bnd} and, therefore,
should be treated as a nonconforming approximation of $u$. 

As before, we choose a correction function $\varphi\in K(\widehat v_\epsilon)$ and set
\[
v=\pi_\varphi\widehat v_\epsilon=\widehat v_\epsilon+\varphi
\in V_0(\Omega),\qquad
\eo:=v-\Pi_Sv.
\]
The corrected velocity $v$ satisfies the prescribed boundary conditions and is a conforming approximation
of $u$ obtained by applying the correction operator $\pi_\varphi$ to the FDM approximation $\widehat v_\epsilon$.

\paragraph{Errors of conforming approximations}
As before we define the errors $e_u=v-u$ and $e_\sigma=\widehat\tau_\epsilon-\sigma$.
Set $\tau=\widehat\tau_\epsilon$ and $\psi=\widehat q_\epsilon$ in \eqref{err-sq} and drop the nonnegative term $\|\rho(e_u - \eo) + \rho^{-1}\mathcal{R}_1(v,\tau,\psi)\|^2_\Omega$
from its left-hand side. We arrive at the estimate
\begin{multline}\label{ErModGen_con}
\|e_\sigma-\nu\varepsilon(\eo)\|_{\nu^{-1},\Omega}^2+\NT e_u\NT_a^2
\le \|\mathcal R_2(v,\widehat\tau_\epsilon)\|_{\nu^{-1},\Omega}^2
   +\|\rho^{-1}\mathcal R_1(v,\widehat\tau_\epsilon,\widehat q_\epsilon)\|_\Omega^2
   +\NT\eo\NT_a^2,
\end{multline}
where from \eqref{KP} and \eqref{LOmega} it follows that
\begin{equation}\label{div-est}
\NT\eo\NT_a\le \mathcal{D}(v):=\mathrm d_\Omega\mathrm L_\Omega
\|\operatorname{div}v\|_\Omega.
\end{equation}
We conclude that
\begin{equation}\label{approx-majorant}
\NT e_u\NT_a^2\le\mathcal M_\varphi^2:=\|\mathcal R_2(v,\widehat\tau_\epsilon)\|_{\nu^{-1},\Omega}^2+\|\rho^{-1}\mathcal R_1(v,\widehat\tau_\epsilon,
\widehat q_\epsilon)\|_\Omega^2+\mathcal{D}^2(v).
\end{equation}
\begin{remark}
If a certain reconstruction $\vo\in\mathring S^1(\Omega)$ 
is available, then the quantity $\NT v-\vo\NT_a$
can be used instead of $\mathcal{D}(v)$.
\end{remark}
\begin{remark}
\label{cor:approx:corrector}
In (\ref{approx-majorant}), the majorant is computed using the function $v\in V_0(\Omega)$. We can
represent it in a somewhat different form that uses the FDM 
approximation $\widehat v_\epsilon$.
Indeed, $v=\widehat v_\epsilon+\varphi$, so that
\[
\begin{aligned}
\mathcal R_1(v,\widehat\tau_\epsilon,\widehat q_\epsilon)
&=\mathcal R_1(\widehat v_\epsilon,\widehat\tau_\epsilon,
\widehat q_\epsilon)-\rho^2\varphi,\\
\mathcal R_2(v,\widehat\tau_\epsilon)
&=\mathcal R_2(\widehat v_\epsilon,\widehat\tau_\epsilon)
-\nu\varepsilon(\varphi).
\end{aligned}
\]
We apply Young's inequality with the parameter $\theta>0$
and find that
\begin{multline*}
\mathcal M_\varphi^2
\le (1+\theta)\Bigl[
    \|\mathcal R_2(\widehat v_\epsilon,\widehat\tau_\epsilon)\|_{\nu^{-1},\Omega}^2
    +\|\rho^{-1}\mathcal R_1(\widehat v_\epsilon,\widehat\tau_\epsilon,\widehat q_\epsilon)\|_\Omega^2
    \Bigr]\\
+(1+\theta^{-1})\NT\varphi\NT_a^2+\mathcal{D}^2(\widehat v_\epsilon+\varphi),
\end{multline*}
where the last two terms can be replaced by 
$
(1+\theta^{-1})a(\varphi,\varphi)
+\mathrm d_\Omega^2\mathrm L_\Omega^2
\|\operatorname{div}(\widehat v_\epsilon+\varphi)\|_\Omega^2.
$
Hence if $\theta$ is given, then finding $\varphi$ is reduced 
to minimization of the quadratic functional over $\varphi\in K(\widehat v_\epsilon)$.
\end{remark}
\paragraph{Errors of nonconforming approximations}
\label{prop:approx:nonconforming}
It is easy to see that
\begin{equation}\label{noncon-velocity}
\NT\widehat v_\epsilon-u\NT_a\le\NT v-u\NT_a+\NT\varphi\NT_a
\le\mathcal M_\varphi+\NT\varphi\NT_a.
\end{equation}

\begin{proposition}
\label{cor:noncon}
The combined velocity and stress error satisfies the estimate
\begin{multline}\label{noncon_1}
\Bigl(\|\nu\varepsilon(\widehat v_\epsilon)-\sigma\|_{\nu^{-1},\Omega}^2
      +\NT\widehat v_\epsilon-u\NT_a^2\Bigr)^{1/2}\\
\le\mathcal M_\varphi
   +\Bigl[\bigl(\|\mathcal R_2(\widehat v_\epsilon,\widehat\tau_\epsilon)\|_{\nu^{-1},\Omega}
          +\mathcal{D}(v)\bigr)^2+\NT\varphi\NT_a^2\Bigr]^{1/2}.
\end{multline}
\end{proposition}
\begin{proof}
Recall  that $\widehat v_\epsilon-u=e_u-\varphi$ and
\[
\nu\varepsilon(\widehat v_\epsilon)-\sigma=\nu\varepsilon(\widehat v_\epsilon)-\wh\tau_\epsilon+e_\sigma=(e_\sigma-\nu\varepsilon(\eo))+\bigl(-\mathcal R_2(\widehat v_\epsilon,\widehat\tau_\epsilon)+\nu\varepsilon(\eo)\bigr).
\]
Hence,
\[
\begin{aligned}
\|\nu\varepsilon(\widehat v_\epsilon)-\sigma\|_{\nu^{-1},\Omega}
&\le\|e_\sigma-\nu\varepsilon(\eo)\|_{\nu^{-1},\Omega}
+\left(\|\mathcal R_2(\widehat v_\epsilon,\widehat\tau_\epsilon)\|_{\nu^{-1},\Omega}+\mathcal{D}(v)\right),\\
\NT\widehat v_\epsilon-u\NT_a
&\le\NT e_u\NT_a+\NT\varphi\NT_a.
\end{aligned}
\]
Applying Minkowski's inequality for sums and using \eqref{ErModGen_con} and \eqref{div-est}, we obtain the desired bound.

\end{proof}

\begin{corollary}
\label{cor:quad}
For any $\varphi\in K(\widehat v_\epsilon)$ and any $\beta>0$, we have
\begin{multline}\label{noncon-quad}
\|\nu\varepsilon(\widehat v_\epsilon)-\sigma\|_{\nu^{-1},\Omega}^2
+\NT\widehat v_\epsilon-u\NT_a^2\leq(1+\beta)\bigl(2\mathcal M_\varphi^2+\mathcal{D}^2(\wh v_\epsilon+\varphi)\bigr)\\
+(1+\beta^{-1})\Bigl(
  \|\mathcal R_2(\widehat v_\epsilon,\widehat\tau_\epsilon)\|_{\nu^{-1},\Omega}^2
  +\NT\varphi\NT_a^2\Bigr)=:\mathcal{H}^2_\varphi.
\end{multline}

\end{corollary}

\begin{proof}
In view of \eqref{proj-min}, we see that
$\NT\eo\NT_a\le\NT e_u\NT_a$. Convexity of the squared norm of $e_\sigma=(e_\sigma-\nu\varepsilon(\mathring e))+\nu\varepsilon(\mathring e)$ together
with \eqref{ErModGen_con} and \eqref{div-est} gives the estimate
\[
\begin{aligned}
\|e_\sigma\|_{\nu^{-1},\Omega}^2+\NT e_u\NT_a^2
&\le2\|e_\sigma-\nu\varepsilon(\eo)\|_{\nu^{-1},\Omega}^2
+2\NT\eo\NT_a^2+\NT e_u\NT_a^2\\
&\le2\mathcal M_\varphi^2+2\NT\eo\NT_a^2-\NT e_u\NT_a^2
\le2\mathcal M_\varphi^2+\mathcal{D}^2(\wh v_\epsilon+\varphi).
\end{aligned}
\]
Applying Young's inequality with  $\beta>0$ to $e_\sigma-\mathcal R_2(\widehat v_\epsilon,\widehat\tau_\epsilon)$
and $e_u-\varphi$ yields \eqref{noncon-quad}.
\end{proof}

As before, minimizing $\mathcal{H}^2_\varphi$ with respect to $\varphi$ gives the sharpest upper bound. 
\paragraph{Estimates for \texorpdfstring{$\rho\ge0$}{nonnegative rho}}
\begin{proposition}
\label{prop:approx:rho-zero-mixed}
For $e_u=v-u$, $e_\sigma=\widehat\tau_\epsilon-\sigma$, and $\rho\ge0$,
the following estimates hold:
\begin{equation}\label{approx-majorant-rho-velocity}
\NT e_u\NT_a^2 \le\left(\|\mathcal R_2(v,\widehat\tau_\epsilon)\|_{\nu^{-1},\Omega}
+\frac{C_\Omega}{\sqrt{\nu_\ominus}}
\|\mathcal R_1(v,\widehat\tau_\epsilon,\widehat q_\epsilon)\|_\Omega\right)^2
+\mathcal D^2(v)
\end{equation}
and
\begin{equation}\label{approx-majorant-rho-compound}
\NT e_u,e_\sigma\NT_\Omega^2
\le \|\mathcal R_2(v,\widehat\tau_\epsilon)\|_{\nu^{-1},\Omega}^2
 +2\mathcal{B}^2(v)
 +2\mathcal{B}(v)\|\mathcal R_2(v,\widehat\tau_\epsilon)\|_{\nu^{-1},\Omega},
\end{equation}
where
\begin{equation}\label{approx-joint-Q}
\mathcal{B}^2(v):=
\frac{C_\Omega^2}{\nu_\ominus}
\|\mathcal R_1(v,\widehat\tau_\epsilon,\widehat q_\epsilon)\|_\Omega^2
+\mathcal{D}^2(v).
\end{equation}
\end{proposition}

\begin{proof}
Set $\wo=u-\Pi_Sv\in\mathring S^1(\Omega)$. Since $e_u=\eo-\wo$
and $a(\eo,\wo)=0$ by \eqref{proj-min}, we have
\[
 \NT e_u\NT_a^2=\NT\eo\NT_a^2+\NT\wo\NT_a^2.
\]
By \eqref{div-est}, the first term does not exceed $\mathcal D^2(v)$.
If $\wo=0$, \eqref{approx-majorant-rho-velocity} follows immediately.

We now estimate the second term for $\wo\ne0$. Since $u-v=\wo-\eo$ and $a(\eo,\wo)=0$, we obtain
\begin{equation}\label{w-norm-interim}
  \NT\wo\NT_a^2=a(u-v,\wo)=\IntO f\cdot\wo\dd x-a(v,\wo).
\end{equation}
$\wo$ is divergence-free and vanishes on $\Gamma$. Thus, integration by parts and the symmetry of $\widehat\tau_\epsilon$ give
\[
 \IntO\bigl((\operatorname{Div}\widehat\tau_\epsilon-\nabla\widehat q_\epsilon)
 \cdot\wo+\widehat\tau_\epsilon:\varepsilon(\wo)\bigr)\dd x=0.
\]
After adding this integral to the right-hand side of \eqref{w-norm-interim} and expanding $a(v,\wo)$ as in \eqref{st-rhs}, we recognise the coefficients
of $\wo$ and $\varepsilon(\wo)$ as $\mathcal R_1$ and $\mathcal R_2$,
respectively. Thus
\begin{equation}\label{approx-w-id}
 \NT\wo\NT_a^2
 =\IntO\bigl(\mathcal R_1(v,\widehat\tau_\epsilon,\widehat q_\epsilon)\cdot\wo
   +\mathcal R_2(v,\widehat\tau_\epsilon):\varepsilon(\wo)\bigr)\dd x.
\end{equation}
The Cauchy--Schwarz inequality, together with \eqref{KP} for the first
term in \eqref{approx-w-id}, gives
\begin{align}
 \left|\IntO\mathcal R_1(v,\widehat\tau_\epsilon,\widehat q_\epsilon)\cdot\wo\dd x\right|
 &\le\frac{C_\Omega}{\sqrt{\nu_\ominus}}
 \|\mathcal R_1(v,\widehat\tau_\epsilon,\widehat q_\epsilon)\|_\Omega
 \NT\wo\NT_a,\label{approx-r1-bound}\\
 \left|\IntO\mathcal R_2(v,\widehat\tau_\epsilon):\varepsilon(\wo)\dd x\right|
 &\le\|\mathcal R_2(v,\widehat\tau_\epsilon)\|_{\nu^{-1},\Omega}
 \NT\wo\NT_a.\label{approx-r2-bound}
\end{align}
We first apply \eqref{approx-r1-bound} in \eqref{approx-w-id}
and divide by $\NT\wo\NT_a$ to obtain
\begin{equation}\label{approx-w-est}
 \NT\wo\NT_a
 \le\frac{C_\Omega}{\sqrt{\nu_\ominus}}
 \|\mathcal R_1(v,\widehat\tau_\epsilon,\widehat q_\epsilon)\|_\Omega
 +\frac{1}{\NT\wo\NT_a}\IntO
 \mathcal R_2(v,\widehat\tau_\epsilon):\varepsilon(\wo)\dd x.
\end{equation}
By \eqref{approx-r2-bound}, the last term in \eqref{approx-w-est} is bounded by
$\|\mathcal R_2(v,\widehat\tau_\epsilon)\|_{\nu^{-1},\Omega}$.
Substituting the resulting bound for $\NT\wo\NT_a$ and the estimate
\eqref{div-est} for $\NT\eo\NT_a$ into the orthogonal decomposition
above proves \eqref{approx-majorant-rho-velocity}.

To prove \eqref{approx-majorant-rho-compound}, we use \eqref{err-main}
in the form \eqref{err-proj} with $\vo=\Pi_Sv$, $\tau=\widehat\tau_\epsilon$
and $\psi=\widehat q_\epsilon$. We expand the first two squares on the
left and use
\[
 e_\sigma=\mathcal R_2(v,\widehat\tau_\epsilon)+\nu\varepsilon(e_u),
 \qquad \eo-e_u=\wo,\qquad a(e_u,\eo)=\NT\eo\NT_a^2.
\]
This gives
\begin{equation}\label{approx-joint-step}
\begin{aligned}
 \NT e_u,e_\sigma\NT_\Omega^2
 =\|\mathcal R_2(v,\widehat\tau_\epsilon)\|_{\nu^{-1},\Omega}^2
   +2\NT\eo\NT_a^2+2\IntO\bigl(\mathcal R_1(v,\widehat\tau_\epsilon,\widehat q_\epsilon)\cdot\wo
   +\mathcal R_2(v,\widehat\tau_\epsilon):\varepsilon(\eo)\bigr)\dd x.
\end{aligned}
\end{equation}
If $\wo=0$, the term involving $\mathcal R_1$ vanishes.
The Cauchy--Schwarz inequality and the bound
$\NT\eo\NT_a\le\mathcal D(v)\le\mathcal B(v)$ from
\eqref{div-est} and \eqref{approx-joint-Q} then give
\eqref{approx-majorant-rho-compound}.

For $\wo\ne0$, we first apply \eqref{approx-r1-bound} in
\eqref{approx-joint-step} to obtain
\[
\begin{aligned}
 \NT e_u,e_\sigma\NT_\Omega^2
 &\le \|\mathcal R_2(v,\widehat\tau_\epsilon)\|_{\nu^{-1},\Omega}^2
   +2\NT\eo\NT_a^2
 +2\IntO\mathcal R_2(v,\widehat\tau_\epsilon):\varepsilon(\eo)\dd x+\frac{2C_\Omega}{\sqrt{\nu_\ominus}}
   \|\mathcal R_1(v,\widehat\tau_\epsilon,\widehat q_\epsilon)\|_\Omega
   \NT\wo\NT_a.
\end{aligned}
\]
We then use \eqref{approx-w-est} to bound $\NT\wo\NT_a$ in the last term.
This gives
\[
\begin{aligned}
 \NT e_u,e_\sigma\NT_\Omega^2
 &\le \|\mathcal R_2(v,\widehat\tau_\epsilon)\|_{\nu^{-1},\Omega}^2
   +2\left(\NT\eo\NT_a^2+\frac{C_\Omega^2}{\nu_\ominus}
   \|\mathcal R_1(v,\widehat\tau_\epsilon,\widehat q_\epsilon)\|_\Omega^2\right)+2\IntO\mathcal R_2(v,\widehat\tau_\epsilon):\varepsilon(\eo)\dd x\\
 &\quad+\frac{2C_\Omega}{\sqrt{\nu_\ominus}}
   \|\mathcal R_1(v,\widehat\tau_\epsilon,\widehat q_\epsilon)\|_\Omega
   \IntO\mathcal R_2(v,\widehat\tau_\epsilon):
   \varepsilon\!\left(\frac{\wo}{\NT\wo\NT_a}\right)\dd x.
\end{aligned}
\]
By linearity of $\varepsilon$, the last two terms combine into a single
integral. Applying the Cauchy--Schwarz inequality as in
\eqref{approx-r2-bound}, we obtain
\[
\begin{aligned}
 &2\IntO\mathcal R_2(v,\widehat\tau_\epsilon):
   \varepsilon\!\left(\eo+
   \frac{C_\Omega}{\sqrt{\nu_\ominus}}
   \|\mathcal R_1(v,\widehat\tau_\epsilon,\widehat q_\epsilon)\|_\Omega
   \frac{\wo}{\NT\wo\NT_a}\right)\dd x\\
 &\quad\le 2\|\mathcal R_2(v,\widehat\tau_\epsilon)\|_{\nu^{-1},\Omega}
   \biggl|\!\biggl|\!\biggl|\eo+
   \frac{C_\Omega}{\sqrt{\nu_\ominus}}
   \|\mathcal R_1(v,\widehat\tau_\epsilon,\widehat q_\epsilon)\|_\Omega
   \frac{\wo}{\NT\wo\NT_a}\biggr|\!\biggr|\!\biggr|_a.
\end{aligned}
\]
Since $a(\eo,\wo)=0$, the cross term vanishes when we square the energy
norm on the right. Together with \eqref{div-est}, this gives
\begin{equation}\label{approx-sum-bound}
\begin{aligned}
 \biggl|\!\biggl|\!\biggl|\eo+
   \frac{C_\Omega}{\sqrt{\nu_\ominus}}
   \|\mathcal R_1(v,\widehat\tau_\epsilon,\widehat q_\epsilon)\|_\Omega
   \frac{\wo}{\NT\wo\NT_a}\biggr|\!\biggr|\!\biggr|_a^2=\NT\eo\NT_a^2+\frac{C_\Omega^2}{\nu_\ominus}
   \|\mathcal R_1(v,\widehat\tau_\epsilon,\widehat q_\epsilon)\|_\Omega^2\le\mathcal B^2(v).
\end{aligned}
\end{equation}
Hence the sum of the two integrals is at most
$2\mathcal B(v)\|\mathcal R_2(v,\widehat\tau_\epsilon)\|_{\nu^{-1},\Omega}$.
Combining this estimate with \eqref{approx-sum-bound} proves
\eqref{approx-majorant-rho-compound}.
\end{proof}

The right-hand side of \eqref{approx-majorant-rho-compound} is fully computable and  provides an upper bound on
$\NT v-u\NT_a^2+
\|\widehat\tau_\epsilon-\sigma\|_{\nu^{-1},\Omega}^2$.
\begin{remark}
Since
$
\NT\widehat v_\epsilon-u\NT_a\le\NT e_u\NT_a+\NT\varphi\NT_a$,
adding $\NT\varphi\NT_a$ to the square root of the right-hand side of either
\eqref{approx-majorant-rho-velocity} or \eqref{approx-majorant-rho-compound},
we obtain a computable error bound for the nonconforming approximation
$\widehat v_\epsilon$.
\end{remark}

\paragraph{Bounds for terms arising when \texorpdfstring{$\operatorname{div}v\ne0$}{div v is nonzero}}\label{nonsolenoidal}
For a conforming velocity approximation $v$, the term $\eo=v-\Pi_S v$
vanishes when $\operatorname{div}v=0$. To estimate $\NT\eo\NT_a$ using
\eqref{div-est}, we need an upper bound for $\mathrm L_\Omega$. On a domain of complex
geometry this constant can be difficult to estimate. Following
\cite[Sec.~5.2]{Repin2025}, we use a partition of $\Omega$ into
subdomains on which bounds for the LBB constant and the constants in
Korn's and Friedrichs' inequalities are available.

Let $\Omega_1,\ldots,\Omega_n$ be connected Lipschitz subdomains such that
\begin{equation}\label{ns-partition}
 \overline\Omega=\bigcup_{i=1}^n\overline{\Omega_i},\qquad
 \Omega_i\cap\Omega_j=\varnothing\quad(i\ne j).
\end{equation}
Let $\phi_i$ be the characteristic function of $\Omega_i$ and set
$\Phi=\{\phi_1,\ldots,\phi_n\}$. The space
\[
 V_0^\Phi(\Omega):=\left\{w\in V_0(\Omega)\,\middle|\,
     \int\limits_\Omega\phi_i\operatorname{div}w\,\dd x=0,\quad i=1,\ldots,n
                      \right\}
\]
consists of fields with zero mean divergence on each $\Omega_i$. Thus
\[
 \mathring S^1(\Omega)\subset V_0^\Phi(\Omega)\subset V_0(\Omega).
\]

For every $g_i\in\widetilde L_2(\Omega_i)$, the stability lemma
gives a field $w_{g_i}\in V_0(\Omega_i)$ such that
\[
 \operatorname{div}w_{g_i}=g_i,\qquad
 \|\varepsilon(w_{g_i})\|_{\Omega_i}\le\mathrm L_{\Omega_i}\|g_i\|_{\Omega_i}.
\]
The local form of \eqref{KP} gives
\[
 \|w\|_{\Omega_i}\le C_{\Omega_i}\|\varepsilon(w)\|_{\Omega_i}
 \qquad\forall w\in V_0(\Omega_i).
\]
Set
\begin{equation}\label{ns-local-weights}
 \begin{gathered}
 \nu_{\oplus,\Omega_i}:=\operatorname*{ess\,sup}_{\Omega_i}\nu,\qquad
 \rho_{\oplus,\Omega_i}:=\operatorname*{ess\,sup}_{\Omega_i}\rho,\\
 \mathrm d_{\Omega_i}:=
     \sqrt{\nu_{\oplus,\Omega_i}+\rho_{\oplus,\Omega_i}^2 C_{\Omega_i}^2}.
 \end{gathered}
\end{equation}
Extending $w_{g_i}$ by zero to $\Omega$ and applying these inequalities
in the energy norm gives
\[
 \NT w_{g_i}\NT_a\le\mathrm d_{\Omega_i}\mathrm L_{\Omega_i}\|g_i\|_{\Omega_i}.
\]

For $v\in V_0(\Omega)$, let $g=\operatorname{div}v$ and
$m_i=\int\limits_{\Omega_i}g\,\dd x$. The zero trace of $v$ implies
$\sum_{i=1}^n m_i=0$. Individual integrals may be nonzero. For every
$v_\Phi\in V_0^\Phi(\Omega)$ we have
\begin{equation}\label{ns-balance}
 \int\limits_{\Omega_i}\operatorname{div}(v-v_\Phi)\,\dd x=m_i,
 \qquad i=1,\ldots,n.
\end{equation}
If all $m_i$ vanish, we may take $v_\Phi=v$. Define
\begin{equation}\label{ns-local-majorant}
 \mathcal D_\Phi^2(v_\Phi):=\sum_{i=1}^n
 \mathrm d_{\Omega_i}^2\mathrm L_{\Omega_i}^2
 \|\operatorname{div}v_\Phi\|_{\Omega_i}^2,
\end{equation}
where $\|\operatorname{div}v_\Phi\|_{\Omega_i}
=\|\phi_i\operatorname{div}v_\Phi\|_\Omega$.

\begin{proposition}\label{prop:ns:local}
For every $v\in V_0(\Omega)$ and $v_\Phi\in V_0^\Phi(\Omega)$,
\begin{equation}\label{ns-bound}
 \NT v-\Pi_S v\NT_a
 \le \NT v-v_\Phi\NT_a+\mathcal D_\Phi(v_\Phi).
\end{equation}
\end{proposition}
\begin{proof}
Set $g_i=(\operatorname{div}v_\Phi)|_{\Omega_i}$. By the definition of
$V_0^\Phi(\Omega)$, each $g_i$ has zero mean. Take the fields $w_{g_i}$
above and let $w=\sum_{i=1}^n w_{g_i}$ denote the sum of their zero
extensions. Then $w\in V_0(\Omega)$ and $\operatorname{div}(v_\Phi-w)=0$.
Since the subdomains have disjoint interiors,
\[
 \NT w\NT_a^2=\sum_{i=1}^n\NT w_{g_i}\NT_a^2
 \le\sum_{i=1}^n\mathrm d_{\Omega_i}^2\mathrm L_{\Omega_i}^2
       \|g_i\|_{\Omega_i}^2=\mathcal D_\Phi^2(v_\Phi).
\]
Taking $v_\Phi-w\in\mathring S^1(\Omega)$ in \eqref{proj-min} gives
\[
 \NT v-\Pi_S v\NT_a\le\NT v-v_\Phi+w\NT_a
 \le\NT v-v_\Phi\NT_a+\mathcal D_\Phi(v_\Phi).
\]
\end{proof}

\cite[Sec.~5.2]{Repin2025} gives a general algorithm for the practical construction of $v_\Phi$.
%%%%%%%%%%%%%%%%%%%%%%%%%%%%%%%%

\section{Numerical examples}\label{examples}

\subsection{Pascal's lima\c{c}on}\label{choice_of_phi}
\begin{figure}[htbp]
\centering
\includegraphics[width=\linewidth]{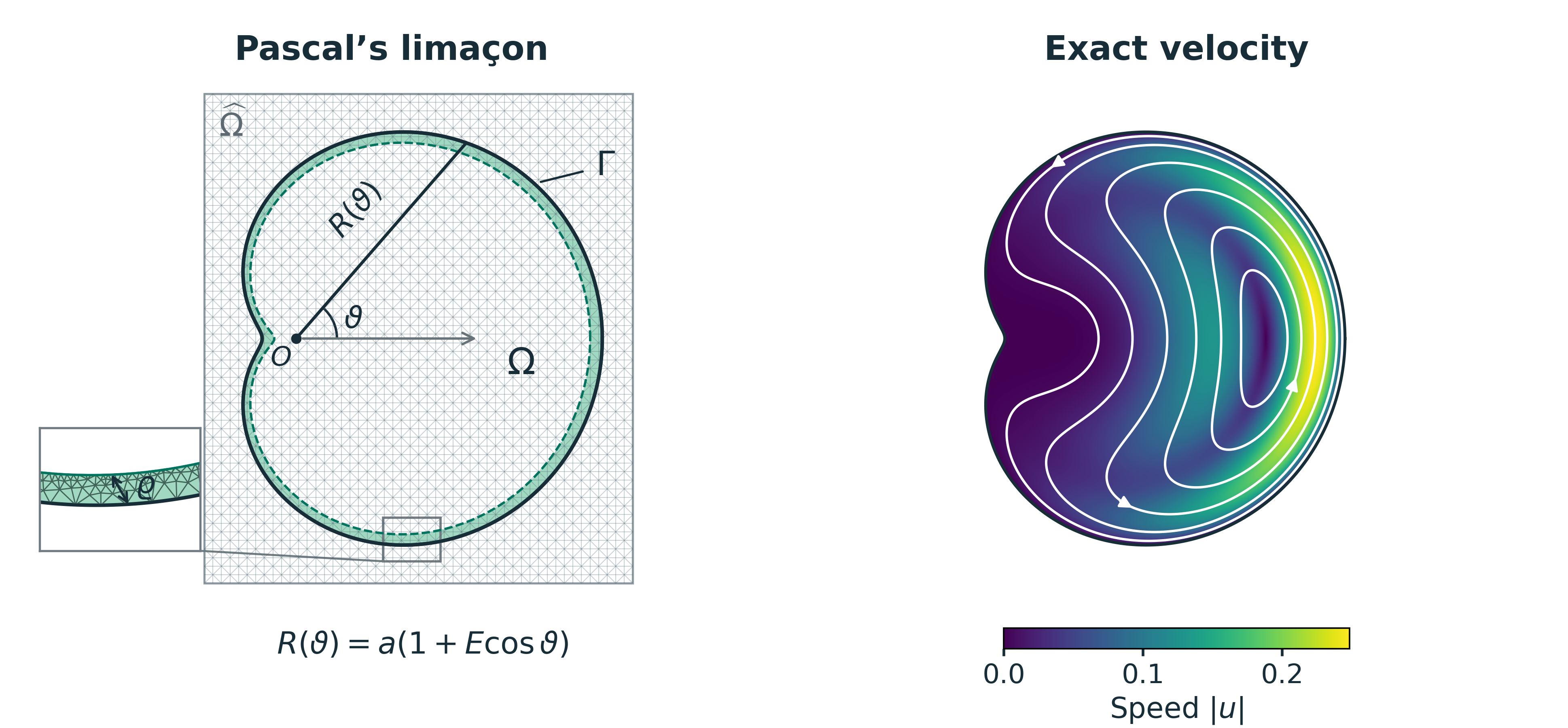}
\caption{Boundary $\Gamma$ on the background grid, with a detail of the
unstructured triangular strip mesh (left). Exact velocity, with color
indicating speed and arrows indicating direction (right).}
\label{fig:limacon_setup}
\end{figure}

We test the error bounds derived in Section~\ref{sec:approximation} against the exact
errors in $\widehat v_\epsilon$ (nonconforming approximation of $u$)
and $v=\pi_\varphi\widehat v_\epsilon$ (conforming approximation). In polar coordinates,  the lima\c{c}on 
domain $\Omega$
(Fig.~\ref{fig:limacon_setup}) has the boundary
$$r=R(\vartheta)=a(1+E\cos\vartheta)\quad\text{with}\;a=5/18,\; E=0.8.
$$
We take $\widehat\Omega=[-0.15,0.55]\times[-0.4,0.4]$. The correction strip
$R(\vartheta)-\varrho<r<R(\vartheta)$, with $\varrho=a/14$, occupies about
$10\%$ of $\Omega$.

For the lima\c{c}on we know the constant $\mathrm L_\Omega^\nabla=2/\sqrt{2-E^2}$, which is the reciprocal 
of the inf--sup constant
\eqref{lbb} where $\|\varepsilon(w)\|_\Omega$ in the denominator is replaced by $\|\nabla w\|_\Omega$~(see \cite{DauBerCosGir}).
Since $2\|\varepsilon(w)\|_\Omega^2
=\|\nabla w\|_\Omega^2+\|\operatorname{div}w\|_\Omega^2$ for $w\in V_0(\Omega)$, we obtain
\begin{equation}
\label{Lnabla}
 \mathrm L_\Omega=\sqrt{\frac{1+(\mathrm L_\Omega^\nabla)^2}{2}}
 =\sqrt{\frac{6-E^2}{2(2-E^2)}}\approx1.404 .
\end{equation}
The Korn and Faber--Krahn inequalities give
$C_\Omega\le\frac{1}{j_{0,1}}\sqrt{\frac{2|\Omega|}{\pi}}\approx0.188$,
where $j_{0,1}$ is the first
positive zero of the Bessel function $J_0$.

For $\nu=1$ and $\rho=2$, we set $X=x/a$, $Y=y/a$, and $s=X^2+Y^2$.  The solution is defined by the
stream function $\mathcal S$ as follows:
\[
 \mathcal S=\alpha a\big[(s-EX)^2-s\big]^2,\qquad
 u=(\partial_y\mathcal S,-\partial_x\mathcal S),\qquad
 p=\alpha\bigl(x-\{x\}_\Omega\bigr).
\]
It is easy to see that  $\operatorname{div}u=0$ and $u=0$ on $\Gamma$ since the bracket
vanishes there. We choose $\alpha>0$ such that $\NT u\NT_a=1$ and compute the right hand side
$f$ from  \eqref{st-mom}.
%%%%%%%%%%%%%%%%%%%%%%%%%%%%%
\paragraph*{Approximation and correction.}
Extended problems $\wh\cP_1$ and $\wh\cP_2$ are solved
on uniform triangular grids of $\widehat\Omega$ with $P^2/P^1$ elements and maximum element
diameter $h\approx1/N$, $N=50,100,200,400$. We use $\epsilon=0.0185h^2$
in $\wh\cP_1$ and $\epsilon=3h$ in $\wh\cP_2$.

On the background grid we reconstruct the initial stress $\widehat\tau_\epsilon$
and pressure $\widehat q_\epsilon$ by weighted least squares, controlling
errors in the viscous stress and in
$\operatorname{Div}\widehat\tau_\epsilon-\nabla\widehat q_\epsilon$.
On the fitted strip mesh we compute the corrector $\varphi$ and the stress
and pressure increments. These three functions vanish on the inner edge and are
extended by zero to the rest of $\Omega$. Setting $\varphi=-\widehat v_\epsilon$
on $\Gamma$ gives $v=\widehat v_\epsilon+\varphi=0$.

For the conforming approximation $v$, we minimize $\mathcal M_\varphi^2$
in \eqref{approx-majorant} over the corrector and the stress and pressure
increments. The resulting fields are also used to evaluate the joint bound
\eqref{approx-majorant-rho-compound} for $\NT e_u,e_\sigma\NT_\Omega$,
where $e_u=v-u$ and $e_\sigma=\widehat\tau_\epsilon-\sigma$.
Here $\widehat\tau_\epsilon$ includes the stress increment.

For the nonconforming approximation $\widehat v_\epsilon$, we minimize
the right-hand sides of \eqref{noncon-velocity} and \eqref{noncon-quad}
separately. We use the minimizer of \eqref{noncon-quad} to evaluate
the joint bound \eqref{noncon_1} for the velocity error
$e_u-\varphi=\widehat v_\epsilon-u$ and the stress error
$\nu\varepsilon(e_u-\varphi)$.

\paragraph*{Errors and estimates.}
Tables~\ref{tab:limacon_tri_bounds} and~\ref{tab:limacon_bounds_2} give
the velocity errors (upper rows) and joint velocity--stress errors (lower
rows), with effectivity index $I$ equal to the bound divided by the measured error.

\begin{table}[!htbp]
\centering\small\setlength{\tabcolsep}{3pt}
\caption{Problem $\wh\cP_1$, $h\approx 1/N$. Velocity and errors
with their majorants. Indices are computed before rounding.}
\label{tab:limacon_tri_bounds}
\begin{tabular*}{\linewidth}{@{\extracolsep{\fill}}rrrr@{\hspace{1.5em}}rrr@{}}
\toprule
&\multicolumn{3}{c}{Conforming approximation}&\multicolumn{3}{c}{Nonconforming approximation}\\
\cmidrule(lr){2-4}\cmidrule(lr){5-7}
&\multicolumn{3}{c}{$\NT v-u\NT_a$}&\multicolumn{3}{c}{$\NT\widehat v_\epsilon-u\NT_a$}\\
$N$ & Error & Bound \eqref{approx-majorant} & $I$ & Error & Bound \eqref{noncon-velocity} & $I$\\
\midrule
50 & 0.0734 & 0.0749 & 1.020 & 0.1340 & 0.2258 & 1.684\\
100 & 0.0363 & 0.0366 & 1.007 & 0.0981 & 0.1378 & 1.405\\
200 & 0.0186 & 0.0187 & 1.009 & 0.0643 & 0.0836 & 1.301\\
400 & 0.0093 & 0.0093 & 1.003 & 0.0453 & 0.0540 & 1.194\\
\addlinespace[.4em]
\cmidrule(lr){2-4}\cmidrule(lr){5-7}
&\multicolumn{3}{c}{$\NT e_u,e_\sigma\NT_\Omega$}&\multicolumn{3}{c}{$\Bigl(\|\nu\varepsilon(\widehat v_\epsilon)-\sigma\|_{\nu^{-1},\Omega}^2+\NT\widehat v_\epsilon-u\NT_a^2\Bigr)^{1/2}$}\\
$N$ & Error & Bound \eqref{approx-majorant-rho-compound} & $I$ & Error & Bound \eqref{noncon_1} & $I$\\
\midrule
50 & 0.0739 & 0.0835 & 1.130 & 0.1894 & 0.2844 & 1.501\\
100 & 0.0365 & 0.0395 & 1.082 & 0.1386 & 0.1814 & 1.308\\
200 & 0.0187 & 0.0201 & 1.078 & 0.0908 & 0.1119 & 1.231\\
400 & 0.0094 & 0.0099 & 1.061 & 0.0640 & 0.0739 & 1.155\\
\bottomrule
\end{tabular*}
\end{table}
\begin{table}[!htbp]
\centering\small\setlength{\tabcolsep}{3pt}
\caption{Problem $\wh\cP_2$, $h\approx 1/N$.}
\label{tab:limacon_bounds_2}
\begin{tabular*}{\linewidth}{@{\extracolsep{\fill}}rrrr@{\hspace{1.5em}}rrr@{}}
\toprule
&\multicolumn{3}{c}{Conforming approximation}&\multicolumn{3}{c}{Nonconforming approximation}\\
\cmidrule(lr){2-4}\cmidrule(lr){5-7}
&\multicolumn{3}{c}{$\NT v-u\NT_a$}&\multicolumn{3}{c}{$\NT\widehat v_\epsilon-u\NT_a$}\\
$N$ & Error & Bound \eqref{approx-majorant} & $I$ & Error & Bound \eqref{noncon-velocity} & $I$\\
\midrule
50 & 0.0700 & 0.0856 & 1.224 & 0.3316 & 0.4094 & 1.235\\
100 & 0.0256 & 0.0337 & 1.319 & 0.2736 & 0.2905 & 1.062\\
200 & 0.0159 & 0.0194 & 1.222 & 0.2209 & 0.2275 & 1.030\\
400 & 0.0120 & 0.0132 & 1.101 & 0.1753 & 0.1790 & 1.021\\
\addlinespace[.4em]
\cmidrule(lr){2-4}\cmidrule(lr){5-7}
&\multicolumn{3}{c}{$\NT e_u,e_\sigma\NT_\Omega$}&\multicolumn{3}{c}{$\Bigl(\|\nu\varepsilon(\widehat v_\epsilon)-\sigma\|_{\nu^{-1},\Omega}^2+\NT\widehat v_\epsilon-u\NT_a^2\Bigr)^{1/2}$}\\
$N$ & Error & Bound \eqref{approx-majorant-rho-compound} & $I$ & Error & Bound \eqref{noncon_1} & $I$\\
\midrule
50 & 0.0808 & 0.1347 & 1.667 & 0.4689 & 0.6023 & 1.285\\
100 & 0.0320 & 0.0541 & 1.688 & 0.3869 & 0.4356 & 1.126\\
200 & 0.0186 & 0.0308 & 1.652 & 0.3124 & 0.3371 & 1.079\\
400 & 0.0130 & 0.0197 & 1.517 & 0.2479 & 0.2625 & 1.059\\
\bottomrule
\end{tabular*}
\end{table}
\FloatBarrier

\begin{figure}[!htbp]
\centering
\includegraphics[width=.94\linewidth]{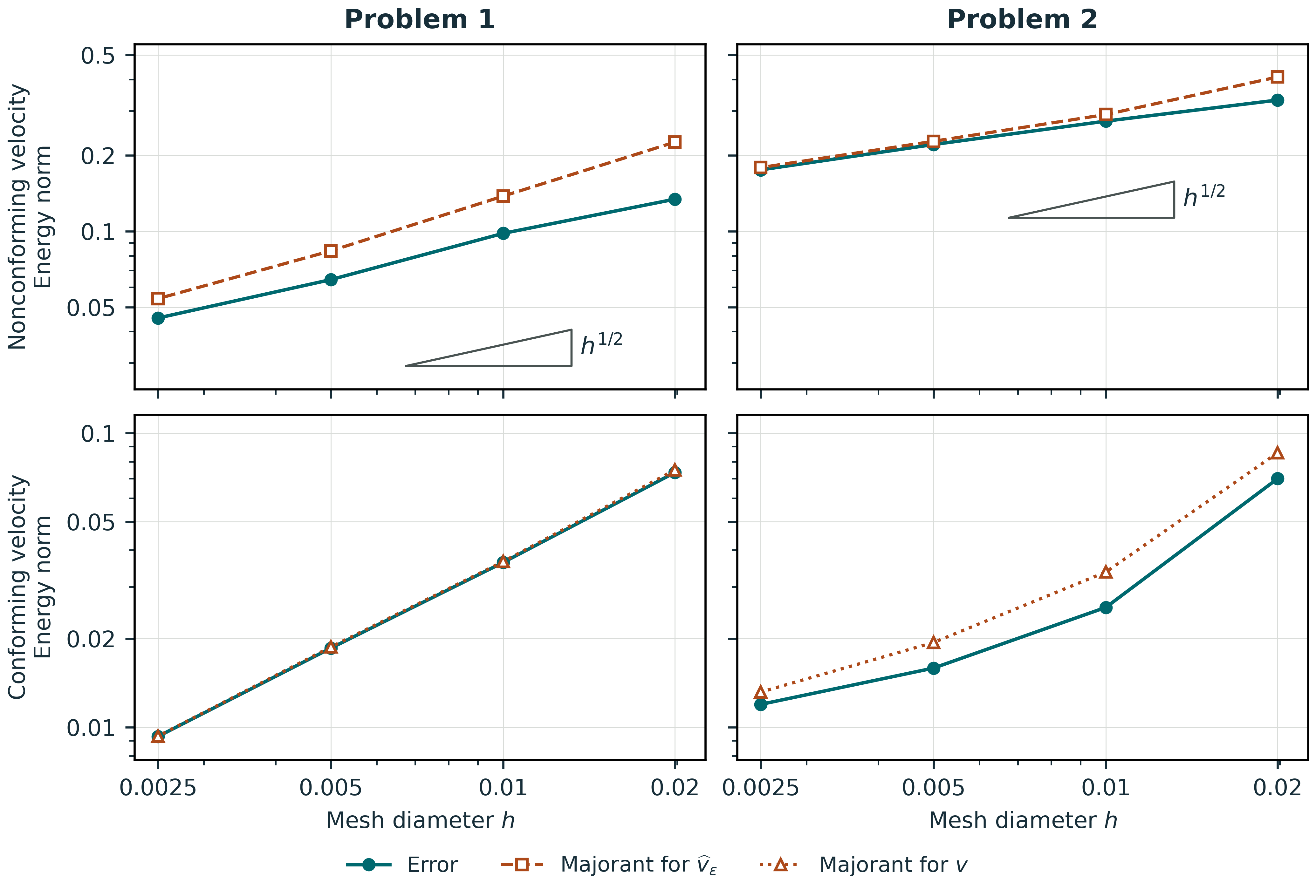}
\caption{Errors $\widehat v_\epsilon-u$ and $e_u$ in the energy norm and the corresponding majorants. 
Nonconforming approximations (top, \eqref{noncon-velocity}) and conforming 
(after the correction)
 (bottom, \eqref{approx-majorant}).}
\label{fig:limacon_original_velocity_rate}
\end{figure}

At $N=100$, triangles cut by $\Gamma$ cover $2.6\%$ of $\Omega$ and
account for about $95\%$ of the squared strain error of $\widehat v_\epsilon$
in both problems. At $N=400$ (Fig.~\ref{fig:limacon_original_velocity_rate}),
correction reduces the energy error from $0.0453$ to $0.0093$ in $\wh\cP_1$
and from $0.1753$ to $0.0120$ in $\wh\cP_2$. The effectivity indices
of \eqref{approx-majorant} are $1.003$ and $1.101$, respectively.

\begin{figure}[!htbp]
\centering
\includegraphics[width=.77\linewidth]{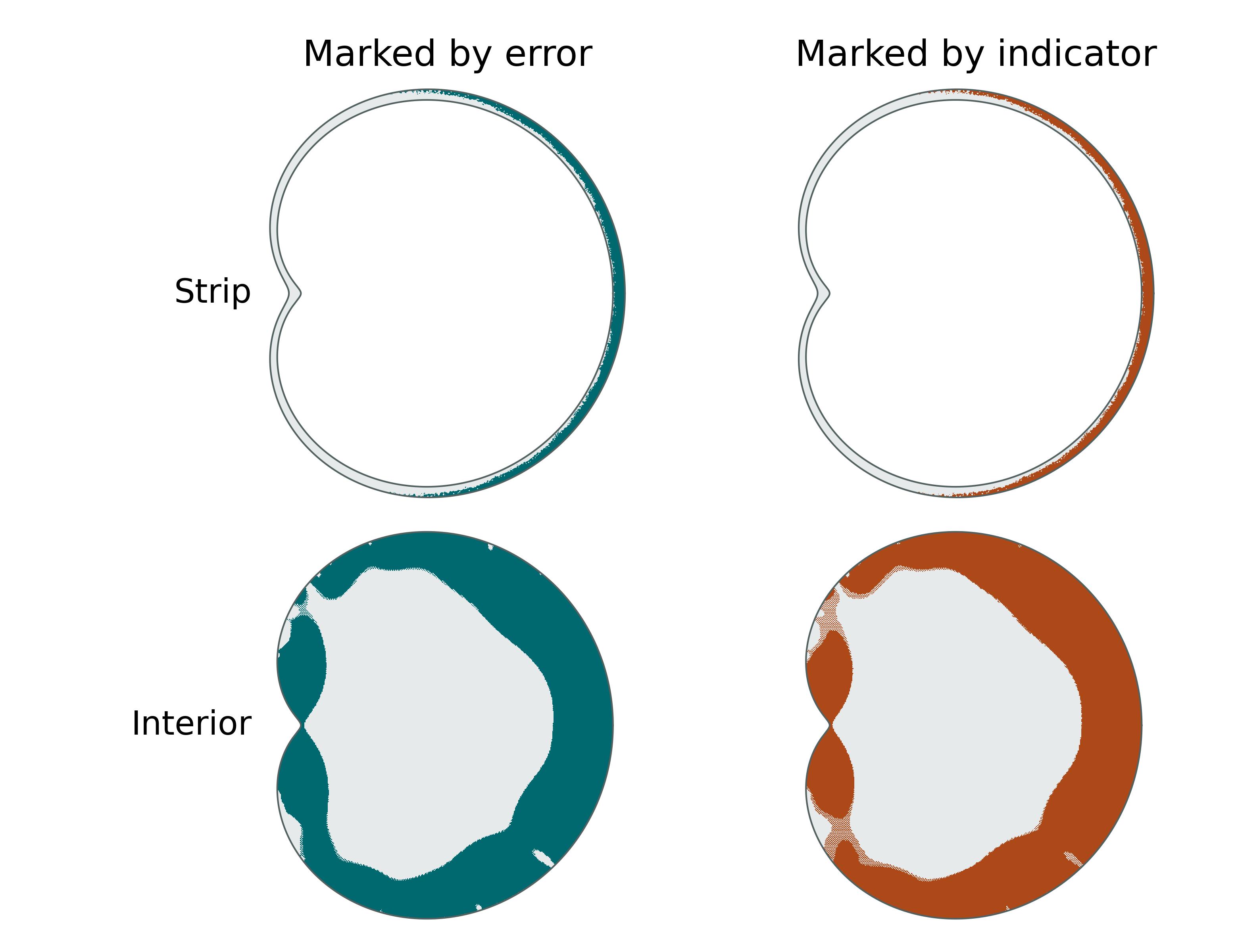}
\caption{D\"orfler marking for Problem $\wh\cP_1$ at $N=400$.
The coincidence level is $99\%$ in the strip and $95\%$ in the interior.}
\label{fig:limacon_tri_markings}
\end{figure}

\begin{figure}[!htbp]
\centering
\includegraphics[width=.77\linewidth]{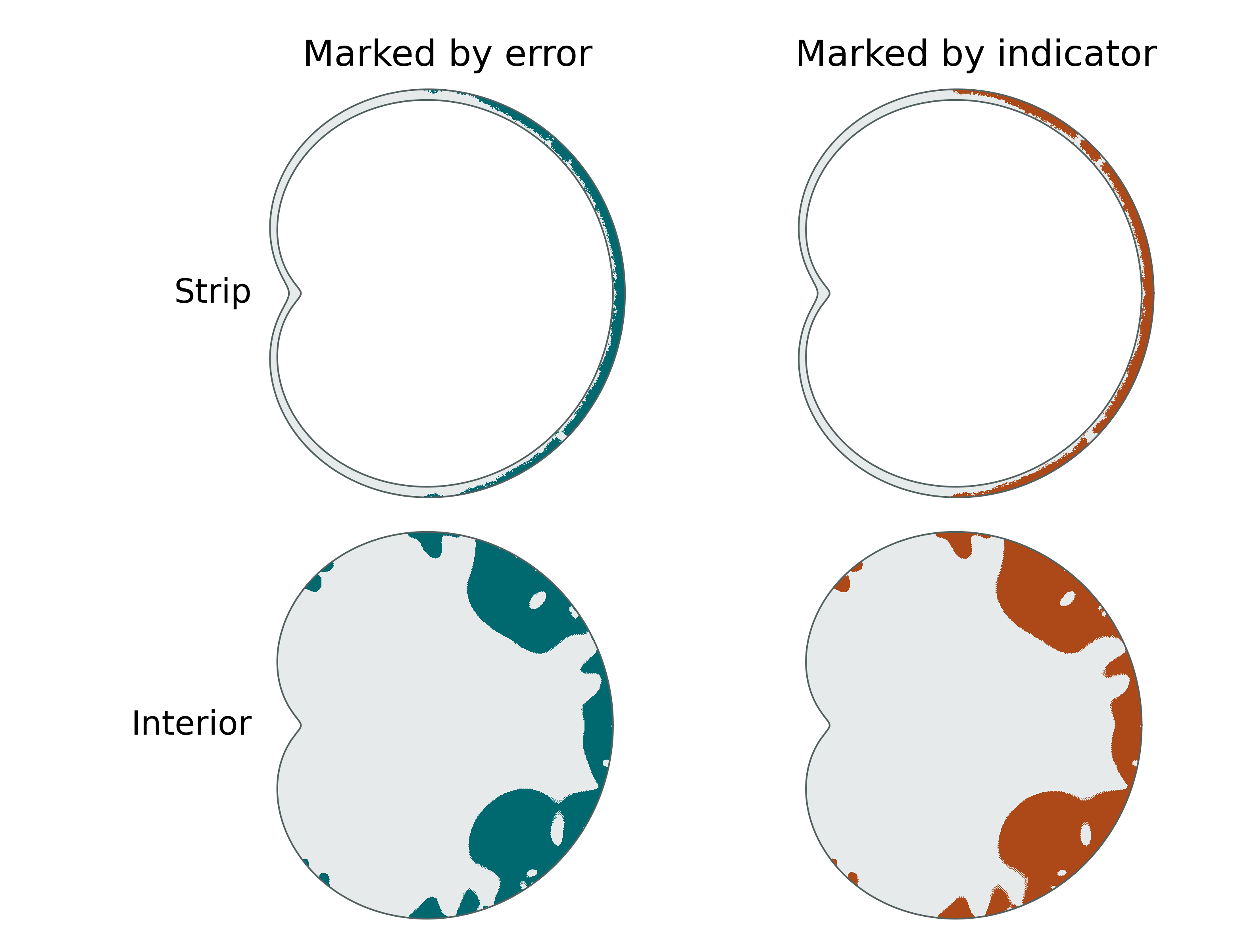}
\caption{D\"orfler marking for Problem $\wh\cP_2$ at $N=400$.
The coincidence level is $83\%$ in the strip and $94\%$ in the interior.}
\label{fig:limacon_markings_2}
\end{figure}

In Figs.~\ref{fig:limacon_tri_markings} and~\ref{fig:limacon_markings_2},
we apply D\"orfler marking separately in the strip and in the interior.
In each region, triangles are marked in decreasing order of contribution
until they account for at least $70\%$ of the squared energy error of $v$
(set $A$) or of its squared majorant (set $B$). The measure of coincidence
 is the quantity
$\frac{|A\cap B|}{|A\cup B|}$.

\FloatBarrier

\subsection{A channel with a circular cutout}\label{example:channel_with_circular_cutout}
\begin{figure}[!htb]
\centering
\includegraphics[width=\linewidth]{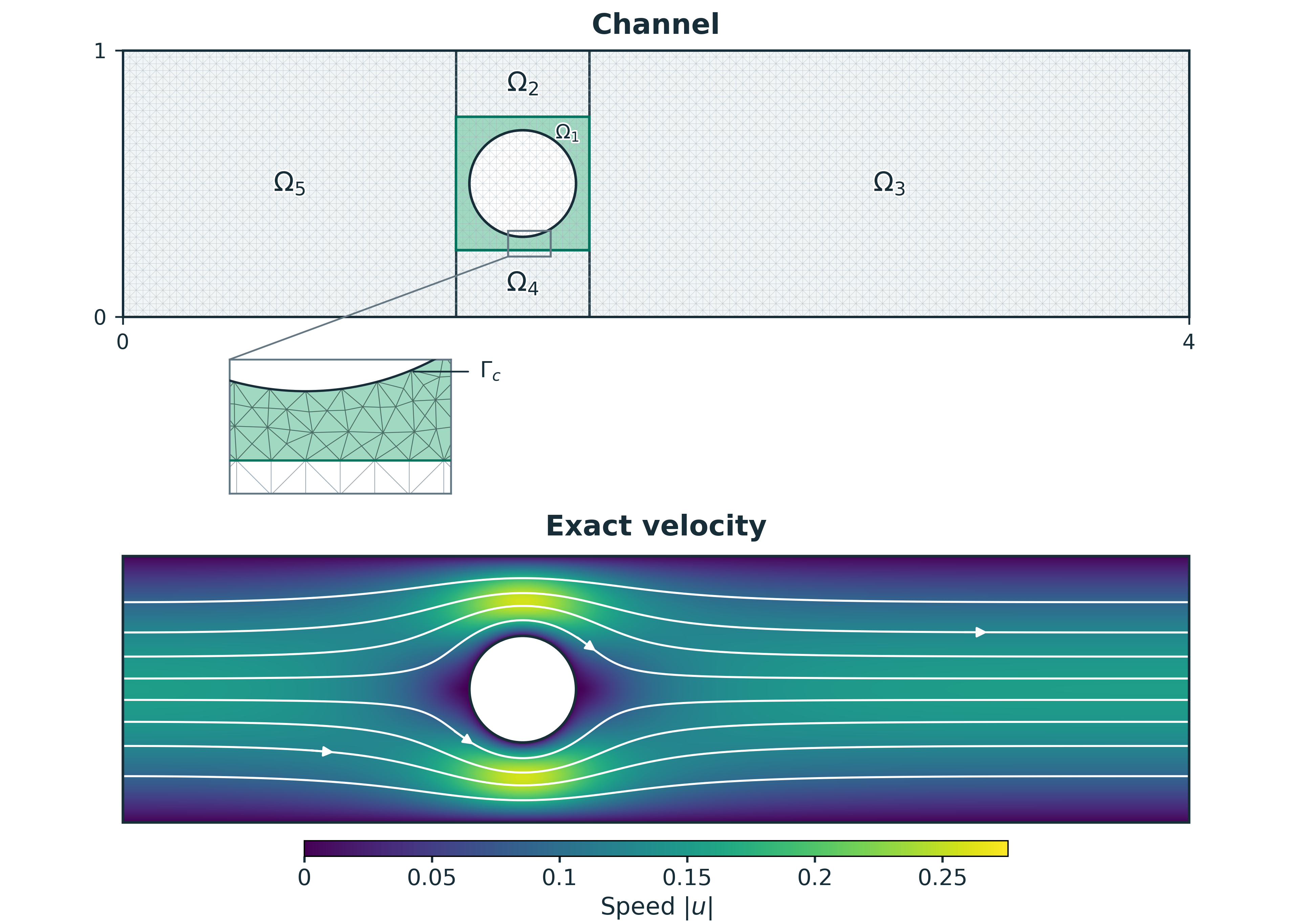}
\caption{Channel geometry and exact velocity. The four rectangles adjoining
the shaded strip $\Omega_1$ are numbered $\Omega_2$--$\Omega_5$ clockwise
from the top. A closer view shows the fitted triangles between the square
and the circle $\Gamma_c$.
The lower plot shows the exact velocity field, with color indicating speed and arrows indicating flow direction.}
\label{fig:channel_boundary_strip_mesh}
\end{figure}

Figure~\ref{fig:channel_boundary_strip_mesh} shows a rectangular channel with
a circular obstacle. Let $B_{R_c}(c)$ denote the open disk of radius
$R_c=0.2$ centered at $c=(1.5,0.5)$, and let $\Gamma_c$ denote its boundary.
The rectangle $\widehat\Omega=(0,4)\times(0,1)$ serves as the extended
domain, and the original domain (occupied by viscous fluid) is $\Omega=\widehat\Omega\setminus\overline{B_{R_c}(c)}$.

At the inlet $x=0$ and the outlet $x=4$, we prescribe the same parabolic
velocity profile $(4\alpha y(1-y),0)$. We choose $\alpha>0$ so that the
exact velocity $u$ has the norm $\NT u\NT_a=1$.
The velocity vanishes on the horizontal walls and on $\Gamma_c$.

As in the first example, $\nu=1$ and $\rho=2$.
Set $X=x-1.5$, $Y=y-1/2$, $r^2=X^2+Y^2$ and $d=r^2-R_c^2$.
The exact velocity $u=(\partial_y\mathcal S,-\partial_x\mathcal S)$
is defined by the stream function
\[
 \mathcal S=\alpha F\!\left(Y\left[
  \frac{d}{d+t\,b(x)^2(1-4Y^2)}\right]^2\right),
\]
where
\[
b(x)=\frac{4}{225}x(4-x)(21-4x),\qquad F(z)=z-\tfrac43z^3.
\]
Before normalization, we fix $\alpha=1$ and choose $t$ to minimize the
velocity energy $a(u,u)$. This gives $t\approx0.0566$.
$u=0$ on the circle and $u=(4\alpha y(1-y),0)$ at both ends.
For the pressure we take
\[
 \widetilde p=-a_1X-a_2\arctan\!\left(\frac{X}{R_c}\right)
               -a_3\frac{X}{r^2},\qquad
 p=\alpha\bigl(\widetilde p-\{\widetilde p\}_\Omega\bigr).
\]
We choose $a_1,a_2,a_3$ to minimize $\|f\|_\Omega^2$, with $f$ given by \eqref{st-mom}.

\paragraph*{Reformulation with homogeneous boundary conditions.}
We choose $G$ so that $G=u$ on $\Gamma$ and set $u_0=u-G$.
For example, we can take $G=(\partial_y\mathcal S_G,-\partial_x\mathcal S_G)$, where
\[
 \mathcal S_G=\alpha F\!\left(Y\left[
 \frac{d}{d+2R_c^2\,b(x)^2(1-4Y^2)}\right]^3\right).
\]
We set $G=0$ in the disk. $G$ is solenoidal on $\widehat\Omega$.

Under the substitution $u=u_0+G$, the original problem
\eqref{st-div}, \eqref{st-var} is equivalent to the following variational
problem with $u_0=0$ on $\Gamma$: find
$(u_0,p)\in V_0(\Omega)\times\widetilde L_2(\Omega)$ such that
\[
\begin{aligned}
 a(u_0,z)-(p,\operatorname{div}z)_\Omega&=(f,z)_\Omega-a(G,z),\\
 (\operatorname{div}u_0,q)_\Omega&=0
\end{aligned}
\]
for every $(z,q)\in V_0(\Omega)\times\widetilde L_2(\Omega)$.
We extend this problem to the full rectangle $\widehat\Omega$ using either
$\wh\cP_1$ or $\wh\cP_3$ and obtain the following variational
problem with $\widehat u_{0,\epsilon}=0$ on rectangle boundary: find $(\widehat u_{0,\epsilon},\widehat p_\epsilon)\in
\widehat V_0(\widehat\Omega)\times\widetilde L_2(\widehat\Omega)$ such that
\[
\begin{aligned}
 \widehat a(\widehat u_{0,\epsilon},\widehat z)
 -(\widehat p_\epsilon,\operatorname{div}\widehat z)_{\widehat\Omega}
   &=(f,\widehat z)_\Omega-a(G,\widehat z),\\
 (\operatorname{div}\widehat u_{0,\epsilon},\widehat q)_{\widehat\Omega}&=0
\end{aligned}
\]
for $(\widehat z,\widehat q)\in
\widehat V_0(\widehat\Omega)\times\widetilde L_2(\widehat\Omega)$.
Let $v_0$ approximate $u_0$ and let $\tau_0$ approximate $\nu\varepsilon(u_0)$.
Since $u=u_0+G$, the velocity and stress errors satisfy
\[
\begin{aligned}
 u-(v_0+G) &= u_0-v_0,\\
 \nu\varepsilon(u)-\bigl(\tau_0+\nu\varepsilon(G)\bigr)
   &= \nu\varepsilon(u_0)-\tau_0.
\end{aligned}
\]

\paragraph*{Correction and error estimates.}
We solve problems $\wh\cP_1$ and $\wh\cP_3$ on the same uniform triangular grid of the
rectangle with $P^2/P^1$ elements. For $N=24,\allowbreak 48,\allowbreak
72,\allowbreak 96,\allowbreak 192$, we use grids
of mesh diameter $h=\sqrt{2}/N$ and set $\epsilon=0.018h^2$ in $\wh\cP_1$
and $\epsilon=0.014h$ in $\wh\cP_3$.

The correction is performed in the strip $\Omega_1$ between $\Gamma_c$
and the square of side length $1/2$ centered at $c$.
Let $\widehat v_{0,\epsilon}$ be the discrete approximation to
$\widehat u_{0,\epsilon}$. We prescribe $\varphi=-\widehat v_{0,\epsilon}$
on $\Gamma_c$ and $\varphi=0$ on the boundary of the square.

We compute the auxiliary fields and the corrector as in
Section~\ref{choice_of_phi} and use the same four majorants.
The main difference is that we use \eqref{ns-bound} to estimate
the nonsolenoidal part of $v_0=\widehat v_{0,\epsilon}+\varphi$.

\paragraph*{Partition of the domain.}
We divide the channel into the five subdomains shown in
Fig.~\ref{fig:channel_boundary_strip_mesh}.

For the strip $\Omega_1$, we have
$\mathrm L_{\Omega_1}^\nabla<15.02$ and $\mathrm L_{\Omega_1}<10.65$ (see Appendix~\ref{app:channel-strip}).

For a rectangle of side lengths $s,t$, the concentric inscribed and
circumscribed disks have radii $r=\min(s,t)/2$ and $R=\sqrt{s^2+t^2}/2$.
The rectangle is star-shaped with respect to the inscribed disk, so the estimate \cite[Theorem~2.3]{CostabelDauge2015} gives
\[
 \mathrm L_D^\nabla\le\frac{1}{\sin\bigl(\tfrac12\arcsin(r/R)\bigr)}.
\]
The last column follows from the relation in Section~\ref{choice_of_phi}
applied to the rounded bounds in the preceding column. Both columns give
upper bounds rounded upwards.
\begin{center}
\begin{tabular}{@{}lcccc@{}}
\toprule
Domain & $(s,t)$ & $r/R$ & Bound for $\mathrm L_D^\nabla$ & Bound for $\mathrm L_D$\\
\midrule
$\Omega_2,\ \Omega_4$ & $(1/2,1/4)$ & $1/\sqrt{5}$  & $4.36$ & $3.17$\\
$\Omega_3$            & $(9/4,1)$   & $4/\sqrt{97}$ & $4.82$ & $3.49$\\
$\Omega_5$            & $(5/4,1)$   & $4/\sqrt{41}$ & $3.03$ & $2.26$\\
\bottomrule
\end{tabular}
\end{center}
For $C_{\Omega_1}$ in \eqref{KP}, we use the same area bound as for the
lima\c{c}on, with $|\Omega_1|=\frac{1}{4}-\pi R_c^2$. For the rectangle
with side lengths $s$ and $t$, we use Korn's inequality and the first
Dirichlet eigenvalue of the rectangle. The resulting bounds are
\[
 C_{\Omega_1}\le\frac{1}{j_{0,1}}\sqrt{\frac{2|\Omega_1|}{\pi}}
 \approx 0.117,\qquad
 C_{\Omega_i}\le\frac{\sqrt{2}}{\pi\sqrt{s^{-2}+t^{-2}}},
 \quad i=2,\ldots,5.
\]

\paragraph*{Construction of $v_\Phi$.}
We use the domain decomposition method proposed in \cite{Repin2015,Repin2017}.
\begin{enumerate}
\item[1)] If $v\in V_0(\Omega)$ has zero mean divergence on each of the
five subdomains, i.e.,
\[
 \mean{\operatorname{div}v}_{\Omega_i}=0,\qquad i=1,\ldots,5,
\]
then $\mathcal D_\Phi(v)$, computed from the local estimates
as in \eqref{ns-local-majorant}, bounds the distance from $v$ to the
set of solenoidal fields.

\item[2)] The divergence of $v_0$ has zero mean on $\Omega$, but not
necessarily on each subdomain. We adjust the normal component of $v_0$
on the internal interfaces so that the corrected field $v_\Phi$ has zero
mean divergence on each of the four rectangles. Since $v_\Phi=0$ on
$\Gamma$, we have
$\displaystyle\int\limits_{\Omega_1}\operatorname{div}v_\Phi\,\dd x
=\displaystyle\int\limits_\Omega\operatorname{div}v_\Phi\,\dd x=0$.
Thus $v_\Phi\in V_0^\Phi(\Omega)$.

\item[3)] To keep $v_\Phi$ close to $v_0$ in the energy norm and
its divergence small, we minimize
\[
 \gamma\NT v_0-v_\Phi\NT_a^2+
 \frac{\gamma}{\gamma-1}\mathcal D_\Phi^2(v_\Phi),
 \qquad \gamma=1.4,
\]
over the remaining degrees of freedom of $v_\Phi$. By Young's inequality,
this expression bounds the square of the right-hand side of \eqref{ns-bound}.
\end{enumerate}

\paragraph*{Numerical results.}
Tables~\ref{tab:channel_bounds_1} and~\ref{tab:channel_bounds_3} present
the velocity errors and the joint errors in velocity and stress,
measured in the same norms as in Table~\ref{tab:limacon_tri_bounds}.
\begin{table}[!htbp]
\centering\small\setlength{\tabcolsep}{3pt}
\caption{Channel, Problem $\wh\cP_1$, $h=\sqrt{2}/N$.}
\label{tab:channel_bounds_1}
\begin{tabular*}{\linewidth}{@{\extracolsep{\fill}}rrrr@{\hspace{1.5em}}rrr@{}}
\toprule
&\multicolumn{3}{c}{Conforming approximation}&\multicolumn{3}{c}{Nonconforming approximation}\\
\cmidrule(lr){2-4}\cmidrule(lr){5-7}
&\multicolumn{3}{c}{$\NT v-u\NT_a$}&\multicolumn{3}{c}{$\NT\widehat v_\epsilon-u\NT_a$}\\
$N$ & Error & Bound \eqref{approx-majorant} & $I$ & Error & Bound \eqref{noncon-velocity} & $I$\\
\midrule
24 & 0.0310 & 0.0816 & 2.631 & 0.0920 & 0.1631 & 1.774\\
48 & 0.0136 & 0.0278 & 2.036 & 0.0554 & 0.0792 & 1.430\\
72 & 0.0085 & 0.0146 & 1.722 & 0.0424 & 0.0541 & 1.276\\
96 & 0.0065 & 0.0099 & 1.531 & 0.0325 & 0.0405 & 1.247\\
192 & 0.0030 & 0.0040 & 1.311 & 0.0233 & 0.0263 & 1.126\\
\addlinespace[.4em]
\cmidrule(lr){2-4}\cmidrule(lr){5-7}
&\multicolumn{3}{c}{$\NT e_u,e_\sigma\NT_\Omega$}&\multicolumn{3}{c}{$\Bigl(\|\nu\varepsilon(\widehat v_\epsilon)-\sigma\|_{\nu^{-1},\Omega}^2+\NT\widehat v_\epsilon-u\NT_a^2\Bigr)^{1/2}$}\\
$N$ & Error & Bound \eqref{approx-majorant-rho-compound} & $I$ & Error & Bound \eqref{noncon_1} & $I$\\
\midrule
24 & 0.0468 & 0.1215 & 2.595 & 0.1299 & 0.2240 & 1.724\\
48 & 0.0163 & 0.0415 & 2.540 & 0.0783 & 0.1103 & 1.410\\
72 & 0.0093 & 0.0218 & 2.339 & 0.0599 & 0.0766 & 1.279\\
96 & 0.0069 & 0.0149 & 2.158 & 0.0459 & 0.0574 & 1.250\\
192 & 0.0031 & 0.0059 & 1.879 & 0.0330 & 0.0376 & 1.139\\
\bottomrule
\end{tabular*}
\end{table}
\begin{table}[!htbp]
\centering\small\setlength{\tabcolsep}{3pt}
\caption{Channel, Problem $\wh\cP_3$, $h=\sqrt{2}/N$.}
\label{tab:channel_bounds_3}
\begin{tabular*}{\linewidth}{@{\extracolsep{\fill}}rrrr@{\hspace{1.5em}}rrr@{}}
\toprule
&\multicolumn{3}{c}{Conforming approximation}&\multicolumn{3}{c}{Nonconforming approximation}\\
\cmidrule(lr){2-4}\cmidrule(lr){5-7}
&\multicolumn{3}{c}{$\NT v-u\NT_a$}&\multicolumn{3}{c}{$\NT\widehat v_\epsilon-u\NT_a$}\\
$N$ & Error & Bound \eqref{approx-majorant} & $I$ & Error & Bound \eqref{noncon-velocity} & $I$\\
\midrule
24 & 0.1152 & 0.1609 & 1.396 & 0.2647 & 0.3474 & 1.313\\
48 & 0.0511 & 0.0664 & 1.300 & 0.2061 & 0.2357 & 1.144\\
72 & 0.0390 & 0.0454 & 1.164 & 0.1845 & 0.2004 & 1.086\\
96 & 0.0293 & 0.0341 & 1.161 & 0.1597 & 0.1709 & 1.071\\
192 & 0.0148 & 0.0164 & 1.107 & 0.1221 & 0.1271 & 1.041\\
\addlinespace[.4em]
\cmidrule(lr){2-4}\cmidrule(lr){5-7}
&\multicolumn{3}{c}{$\NT e_u,e_\sigma\NT_\Omega$}&\multicolumn{3}{c}{$\Bigl(\|\nu\varepsilon(\widehat v_\epsilon)-\sigma\|_{\nu^{-1},\Omega}^2+\NT\widehat v_\epsilon-u\NT_a^2\Bigr)^{1/2}$}\\
$N$ & Error & Bound \eqref{approx-majorant-rho-compound} & $I$ & Error & Bound \eqref{noncon_1} & $I$\\
\midrule
24 & 0.1250 & 0.2513 & 2.010 & 0.3737 & 0.5786 & 1.548\\
48 & 0.0535 & 0.1026 & 1.917 & 0.2912 & 0.3755 & 1.290\\
72 & 0.0400 & 0.0672 & 1.680 & 0.2608 & 0.3135 & 1.202\\
96 & 0.0300 & 0.0504 & 1.681 & 0.2257 & 0.2650 & 1.174\\
192 & 0.0151 & 0.0235 & 1.556 & 0.1727 & 0.1906 & 1.104\\
\bottomrule
\end{tabular*}
\end{table}
\FloatBarrier

\begin{figure}[!htbp]
\centering
\includegraphics[width=.94\linewidth]{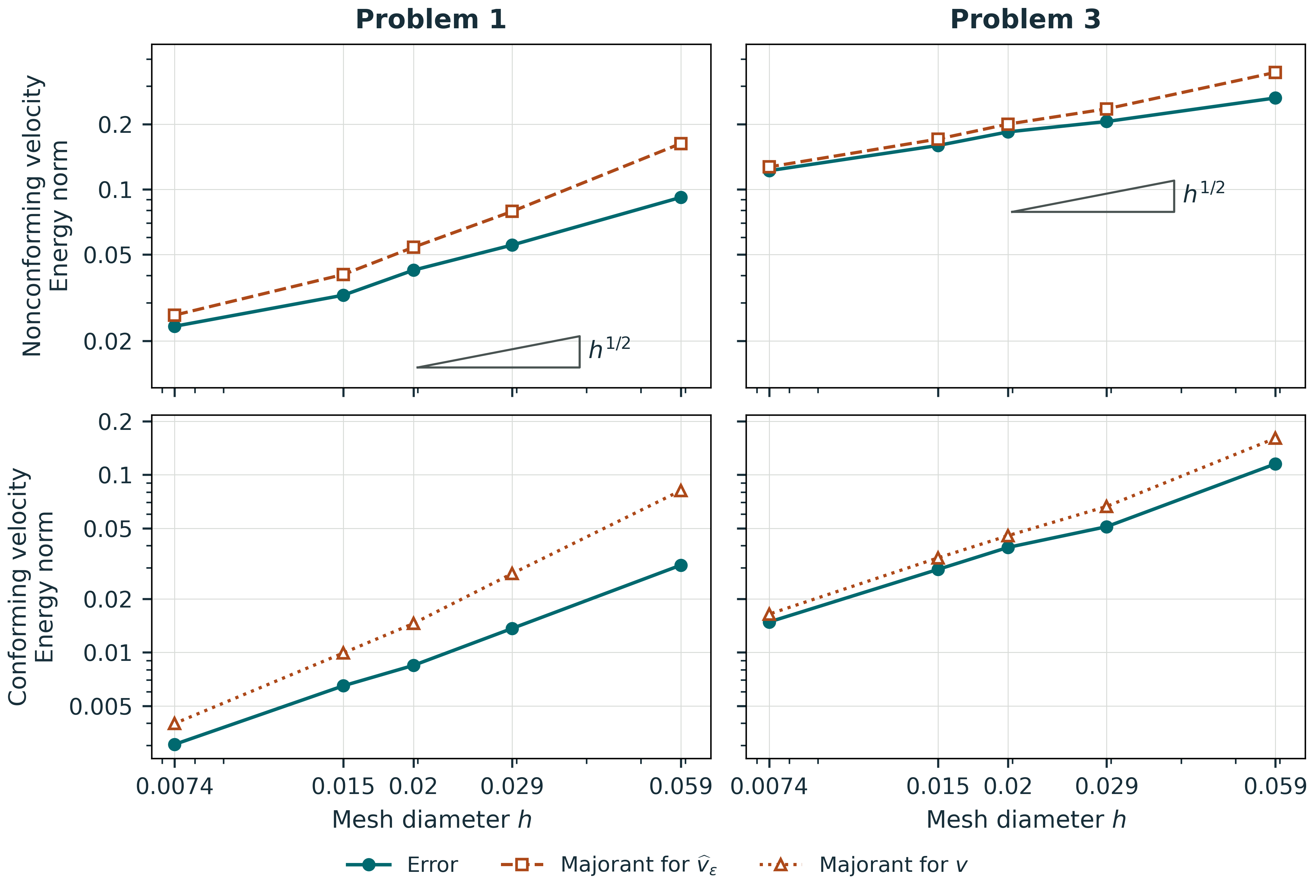}
\caption{Errors $\NT\widehat v_\epsilon-u\NT_a$ and $\NT e_u\NT_a$ for the channel flow.
Nonconforming approximation error and the majorant
\eqref{noncon-velocity} (top row). The bottom row compares the corrected velocity
error with its majorant \eqref{approx-majorant}.}
\label{fig:channel_rates}
\end{figure}
At $N=192$, the original energy errors are $0.0233$ and $0.1221$ in
problems $\wh\cP_1$ and $\wh\cP_3$. Only $0.09\%$ of $\Omega$ lies in triangles cut by the
circle, yet this region accounts for $93\%$ of the squared strain error
in $\wh\cP_1$ and $79\%$ in $\wh\cP_3$. The corrector reduces
the energy errors to $0.0030$ and $0.0148$. In both problems, the corrected
error decreases by about a factor of two from $N=96$ to $N=192$.
On all five meshes, the energy error of the corrected velocity is smaller
in $\wh\cP_1$ than in $\wh\cP_3$. The effectivity index of
\eqref{approx-majorant} is closer to $1$ in $\wh\cP_3$.

\begin{figure}[!htbp]
\centering\includegraphics[width=.80\linewidth]{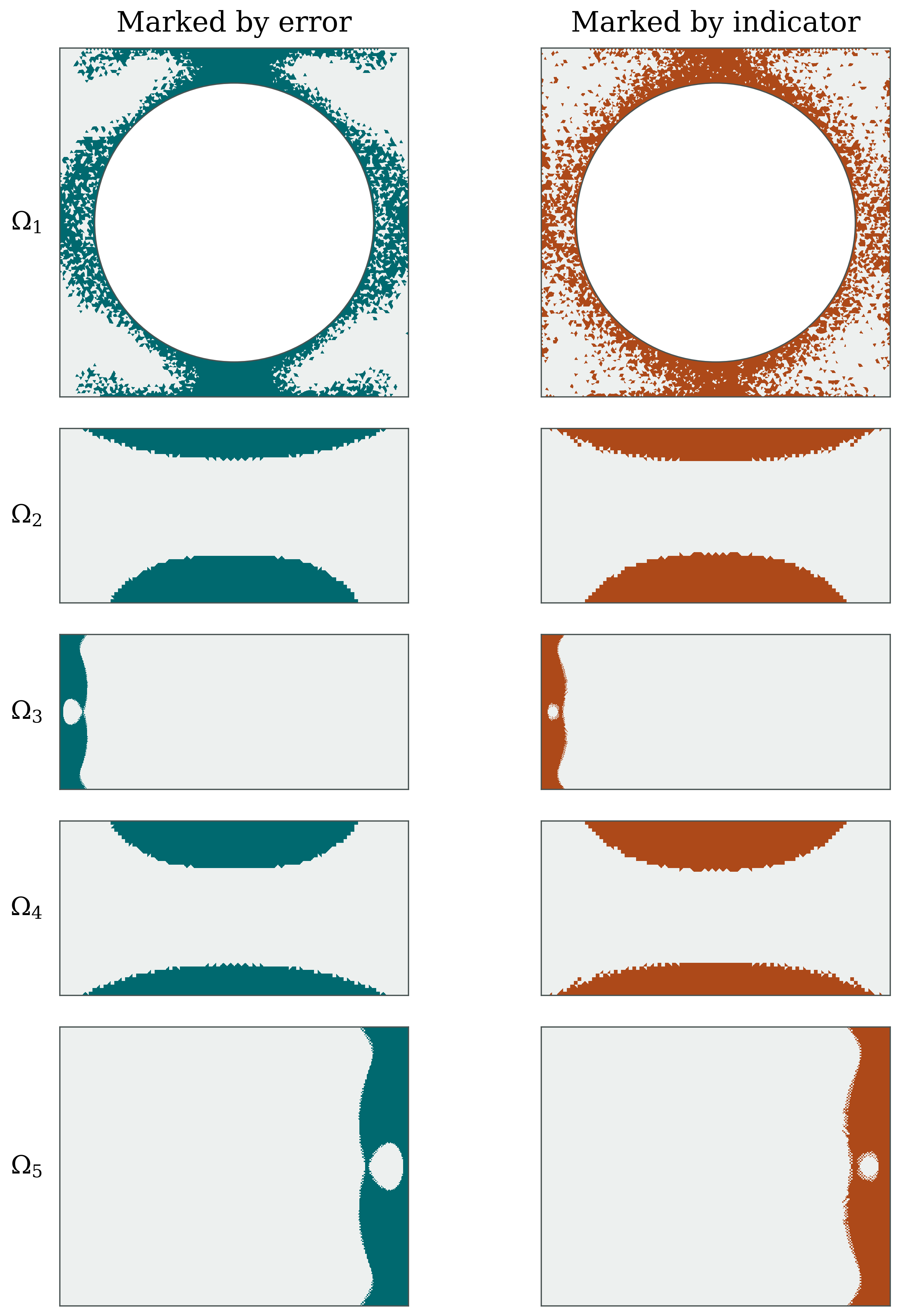}
\caption{Problem $\wh\cP_1$, $N=192$. D\"orfler sets for the corrected velocity
error and \eqref{approx-majorant}. The overlaps in $\Omega_1,\ldots,\Omega_5$ are 60\%, 90\%, 80\%, 90\% and 80\%, respectively.
}
\label{fig:channel_marks_1}
\end{figure}

\begin{figure}[!htbp]
\centering\includegraphics[width=.80\linewidth]{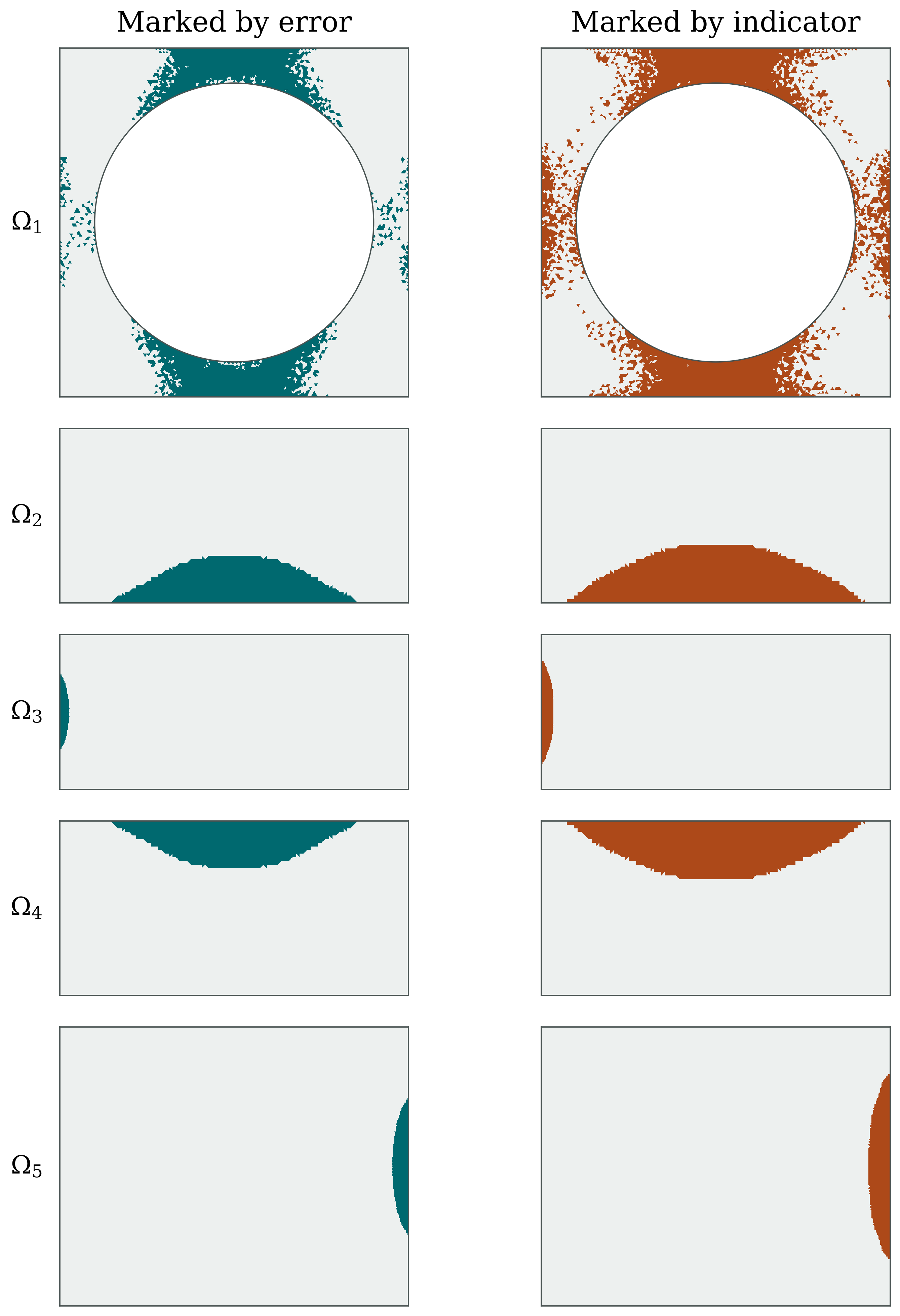}
\caption{Problem $\wh\cP_3$, $N=192$. D\"orfler sets selected independently on each
subdomain as in Fig.~\ref{fig:channel_marks_1}. The overlaps in $\Omega_1,\ldots,\Omega_5$ are 70\%, 65\%, 54\%, 65\% and 55\%, respectively.
}
\label{fig:channel_marks_3}
\end{figure}

\paragraph*{Element contributions.}
Let $A=\NT v_0-v_\Phi\NT_a^2$ and $B=\mathcal D_\Phi^2(v_\Phi)$, and let
$A_T$ and $B_T$ be the corresponding integrals over a triangle $T$.
For $A,B>0$, we distribute the squared right-hand side of \eqref{ns-bound}
over all triangles in $\Omega$ using the fact that
\[
 (\sqrt A+\sqrt B)^2
 =\sum_T\left[
 \left(1+\sqrt{\frac BA}\right)A_T
 +\left(1+\sqrt{\frac AB}\right)B_T
 \right].
\]
If $A=0$ or $B=0$, the contribution of $T$ is $A_T+B_T$.
In Figs.~\ref{fig:channel_marks_1} and~\ref{fig:channel_marks_3}, marking is
independent on each $\Omega_i$.
%%%%%%%%%%%%%%%%%%%%%%%%%%%%%%%%%%%%%%%%%%%%%%%%%
\FloatBarrier
\appendix
\section{Bounds on the constants in the stability lemma for a square with a circular cutout}
\label{app:channel-strip}
The error estimates for the channel flow in
Section~\ref{example:channel_with_circular_cutout} require an upper bound
for the constant $\mathrm L_{\Omega_1}$ of the strip $\Omega_1$ around
the circular obstacle in Fig.~\ref{fig:channel_boundary_strip_mesh}.
Recall that, by the stability lemma, the distance from any $v\in V_0(\Omega_1)$
to the solenoidal subspace $\mathring S^1(\Omega_1)$ in the symmetric
gradient norm is bounded by $\mathrm L_{\Omega_1}\|\operatorname{div}v\|_{\Omega_1}$.
Bounds for rectangles and other stretched domains are given in
\cite{Dobrovolski,Kessler,ChizhonkovOlshanskii}.
For the four adjacent rectangles $\Omega_i,\,i=2,\ldots,5$ we use the
two-disk estimate from \cite[Theorem~2.3]{CostabelDauge2015}.
This estimate does not apply directly to $\Omega_1$ because the strip
is not star-shaped.

\begin{proposition}
Let $\Omega_1$ be the region between a square of side length $1/2$
and a concentric circle of radius $R_c=1/5$. Then
\begin{equation}
\label{Lest}
 15.0149<\mathrm L_{\Omega_1}^\nabla<15.0158,
 \qquad
 10.6406<\mathrm L_{\Omega_1}<10.6413.
\end{equation}
\end{proposition}
After rounding up, we obtain the bounds $15.02$ and $10.65$ used in
Section~\ref{example:channel_with_circular_cutout}.

\begin{proof}
Centering $\Omega_1$ at the origin and scaling it by $R_c^{-1}$,
we obtain the domain
\[
 D=\left(-\frac54,\frac54\right)^2\setminus\overline{B_1(0)}.
\]
By translation and scale invariance, $\mathrm L_D=\mathrm L_{\Omega_1}$ and $\mathrm L_D^\nabla=\mathrm L_{\Omega_1}^\nabla$.
Since $\mathrm L_D^2=\tfrac12\bigl(1+(\mathrm L_D^\nabla)^2\bigr)$,
it suffices to estimate $\mathrm L_D^\nabla$.
We first consider the quarter $Q$ highlighted in Fig.~\ref{fig:D}.
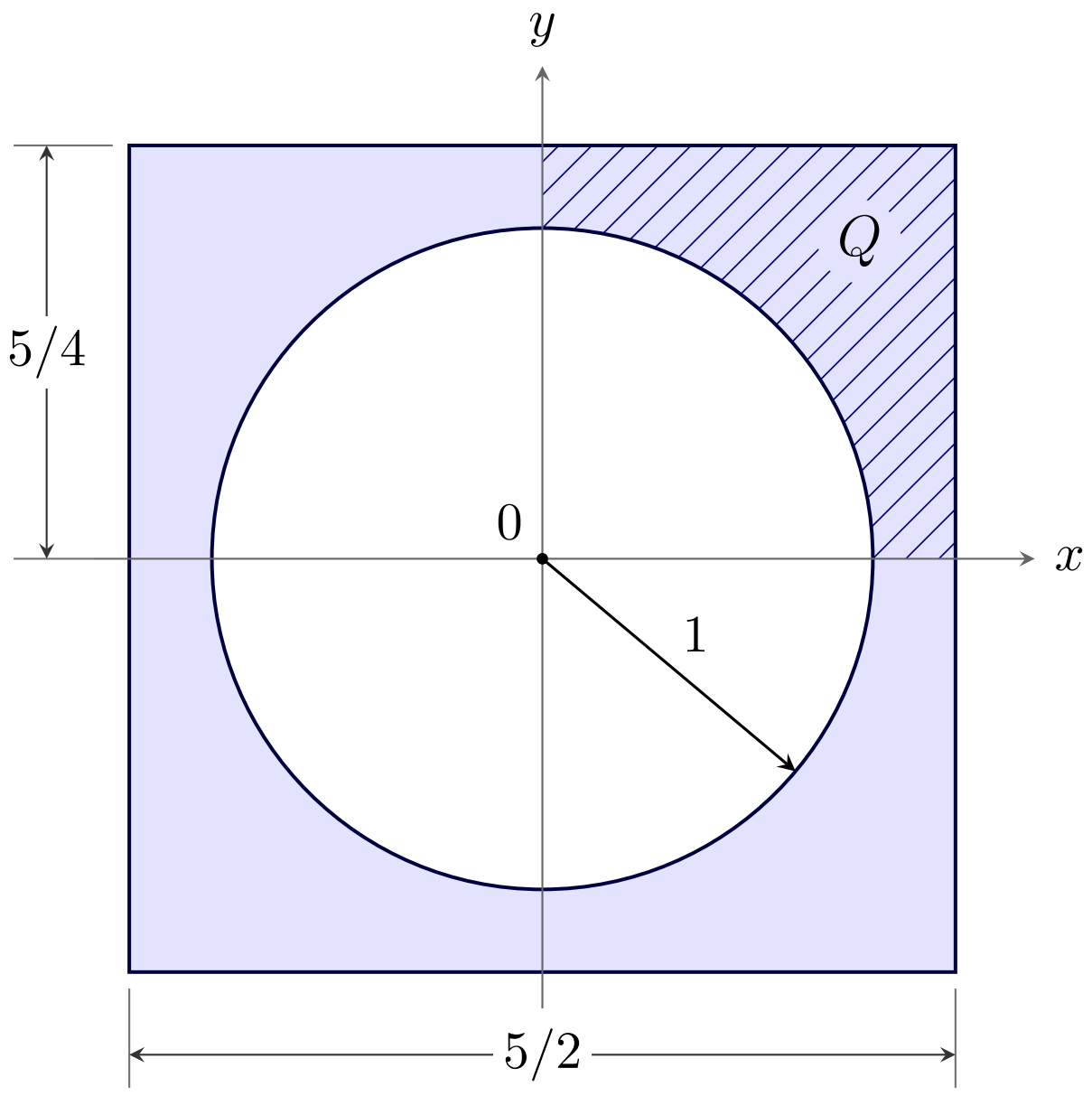
\begin{figure}[!htbp]
\centering
\begin{tikzpicture}[color=black,x=2.42cm,y=2.42cm,font=\small,>=stealth,
    boundary/.style={draw=blue!25!black,line width=.75pt},
    axis/.style={draw=black!60,thin,->},
    dimension/.style={draw=black!80,thin,<->}]
  \pgfmathsetmacro{\halfside}{5/4}
  \fill[blue!11,even odd rule]
    (-\halfside,-\halfside) rectangle (\halfside,\halfside)
    (0,0) circle[radius=1];
  \begin{scope}
    \clip (1,0) arc[start angle=0,end angle=90,radius=1]
      -- (0,\halfside) -- (\halfside,\halfside) -- (\halfside,0) -- cycle;
    \foreach \s in {-1.2,-1.1,...,1.2}
      \draw[blue!50!black, line width=.32pt] (\s,0) -- ++(\halfside,\halfside);
  \end{scope}
  \draw[boundary] (-\halfside,-\halfside) rectangle (\halfside,\halfside);
  \draw[boundary] (0,0) circle[radius=1];
  \draw[axis] (-1.36,0) -- (1.49,0) node[right,black] {$x$};
  \draw[axis] (0,-1.36) -- (0,1.49) node[above,black] {$y$};
  \fill (0,0) circle[radius=1.2pt] node[above left] {$0$};
  \draw[->,semithick] (0,0) -- (-40:1) node[midway,above right,inner sep=2.5pt] {$1$};
  \node[font=\normalsize,fill=blue!11,circle,inner sep=1.2pt] at (.96,.96) {$Q$};
  \draw[thin,black!55] (-1.30,\halfside) -- (-1.6,\halfside)
                       (-1.36,0) -- (-1.6,0);
  \draw[dimension] (-1.5,0) -- (-1.5,\halfside)
    node[midway,fill=white,inner sep=2pt] {$5/4$};
  \draw[thin,black!55] (-\halfside,-1.30) -- (-\halfside,-1.6)
                        (\halfside,-1.30) -- (\halfside,-1.6);
  \draw[dimension] (-\halfside,-1.5) -- (\halfside,-1.5)
    node[midway,fill=white,inner sep=2pt] {$5/2$};
\end{tikzpicture}
\caption{The scaled domain $D$ and its quarter $Q=D\cap\{x>0,\,y>0\}$.}
\label{fig:D}
\end{figure}

We write $z=x+iy$ and $\dd A=\dd x\dd y$.
For a bounded Lipschitz domain $U\subset\mathbb R^2$, let $\mathfrak{F}_{\circ}(U)$
denote the space of square-integrable holomorphic functions on $U$ with zero mean.
For $w\in\mathfrak{F}_{\circ}(U)$, write $w=h+ig$, where
$h=\operatorname{Re}w$ and $g=\operatorname{Im}w$.
By \cite[Theorem~2.1 and Eqs.~(2.4)--(2.5)]{CostabelDauge2015}, we have
\begin{equation}
  \label{fried-ident}
 \left(\mathrm L_U^\nabla\right)^2
 =1+\sup_{0\ne w\in\mathfrak{F}_{\circ}(U)}\frac{\|h\|_U^2}{\|g\|_U^2}.
\end{equation}
Taking $U=D$ in \eqref{fried-ident} and using
$\operatorname{Re}\displaystyle\int\limits_D w^2\dd A=\|h\|_D^2-\|g\|_D^2$, we obtain
\begin{equation}
\label{K-def}
\left(\mathrm L_{D}^\nabla\right)^2=\frac{2}{1-K},
\qquad
 K=\sup_{0\ne w\in\mathfrak{F}_{\circ}(D)} \frac{\operatorname{Re}\displaystyle\int\limits_D w^2\dd A}{\|w\|_D^2}.
\end{equation}
\paragraph*{A bound on one quarter.}
Let $Q$ be the part of $D$ in the first quadrant ($x>0$, $y>0$).
We estimate $\mathrm L_Q^\nabla$ by covering $Q$ with three overlapping
regions (Figure~\ref{fig:quarter-regions}). The upper edge of the lower
end region $E_1=Q\cap\{y<1/3\}$ meets the unit circle at
$P=(\cos\theta,\sin\theta)$, where $\theta=\arcsin(1/3)$.
The tangent at $P$ intersects the $x$-axis at $(1/\cos\theta,0)$.
The tangent segment, the axis and the circular arc enclose the tip $T_1$.
Reflecting this construction across $y=x$ gives the left end
$E_2=Q\cap\{x<1/3\}$ and its tip $T_2$.
Removing both tips from $Q$ leaves the middle region $M$.
Each $E_j$ therefore splits into its tip $T_j$ and its overlap
$O_j=E_j\cap M$ with the middle region.

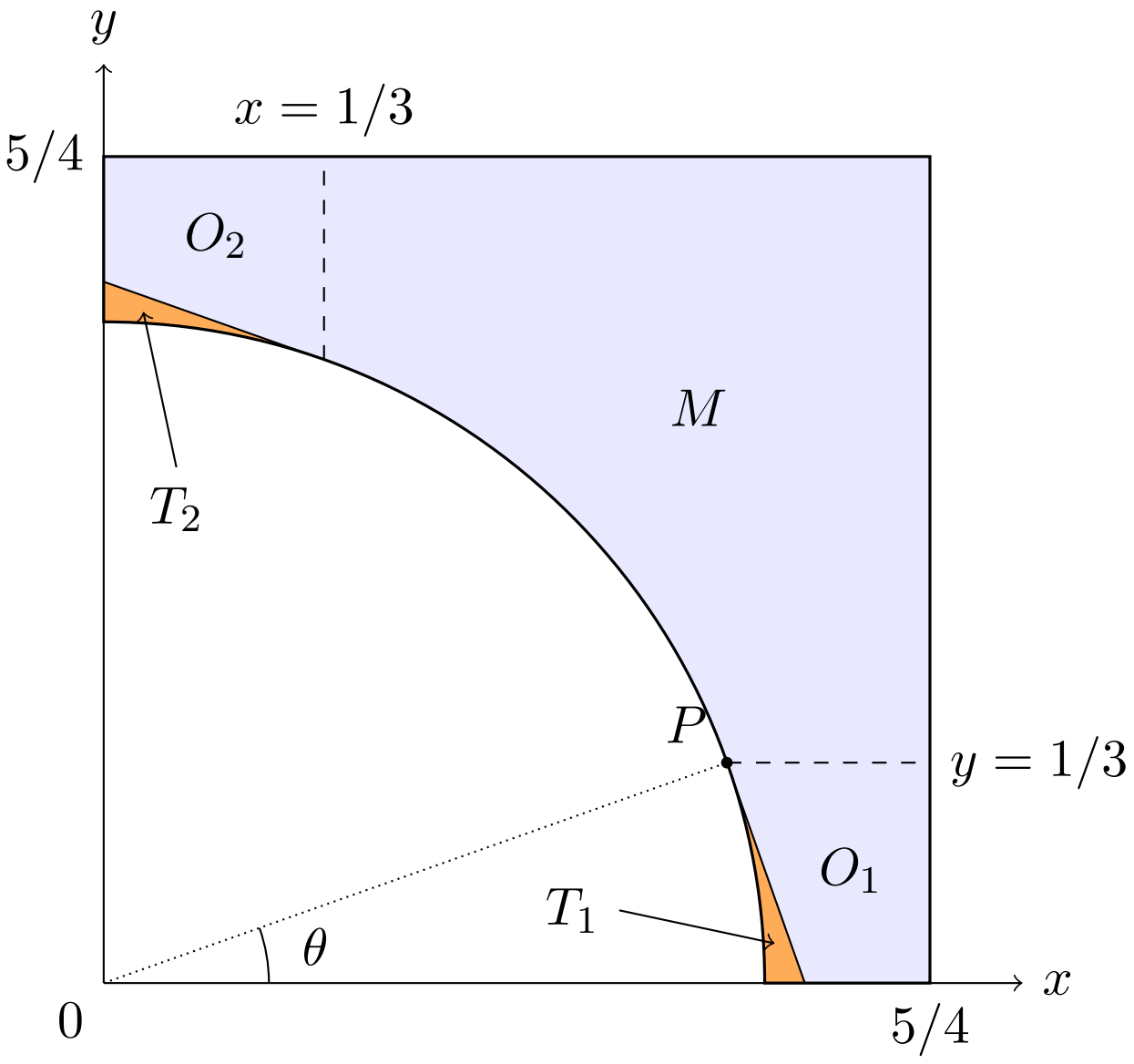
\begin{figure}[htbp]
\centering
\begin{tikzpicture}[x=4.8cm,y=4.8cm,font=\small]
  \pgfmathsetmacro{\side}{5/4}
  \pgfmathsetmacro{\cutheight}{1/3}
  \pgfmathsetmacro{\cutangle}{asin(\cutheight)}
  \pgfmathsetmacro{\cutcos}{cos(\cutangle)}
  \pgfmathsetmacro{\intercept}{1/\cutcos}
  \def\quarterpath{(1,0) arc[start angle=0,end angle=90,radius=1]
    -- (0,\side) -- (\side,\side) -- (\side,0) -- cycle}
  \fill[blue!9] \quarterpath;
  \begin{scope}
    \clip \quarterpath;
    \foreach \flip in {0,1} {
      \begin{scope}[cm={1-\flip,\flip,\flip,1-\flip,(0,0)}]
        \fill[orange!65] (1,0) arc[start angle=0,end angle=\cutangle,radius=1]
          -- (\intercept,0) -- cycle;
        \draw[thin,dashed] (\cutcos,\cutheight) -- (\side,\cutheight);
        \draw[thin] (\cutcos,\cutheight) -- (\intercept,0);
      \end{scope}
    }
  \end{scope}
  \draw[semithick] \quarterpath;
  \draw[->] (0,0) -- (1.39,0) node[right] {$x$};
  \draw[->] (0,0) -- (0,1.39) node[above] {$y$};
  \node[below left] at (0,0) {$0$};
  \node[below] at (\side,0) {$5/4$};
  \node[left] at (0,\side) {$5/4$};
  \draw[thin,densely dotted] (0,0) -- (\cutcos,\cutheight);
  \draw[thin] (0.25,0) arc[start angle=0,end angle=\cutangle,radius=0.25];
  \node at (0.32,0.055) {$\theta$};
  \fill (\cutcos,\cutheight) circle[radius=1.2pt] node[above left] {$P$};
  \node[right] at (\side,\cutheight) {$y=1/3$};
  \node[above] at (\cutheight,\side) {$x=1/3$};
  \node at (0.90,0.87) {$M$};
  \node at (1.13,0.17) {$O_1$};
  \node at (0.17,1.13) {$O_2$};
  \draw[->,thin] (0.78,0.11) node[left] {$T_1$} -- (1.015,0.06);
  \draw[->,thin] (0.11,0.78) node[below] {$T_2$} -- (0.06,1.015);
\end{tikzpicture}
\caption{The subdomain $Q$ in the first quadrant. The middle region $M$, including
the overlaps $O_1$ and $O_2$, is shown in blue and the tips $T_1$ and $T_2$ in orange.}
\label{fig:quarter-regions}
\end{figure}

The triangle with vertices at the origin, $P$
and $(1/\cos\theta,0)$ has area $\tfrac12\tan\theta$. Removing the
unit circular sector of angle $\theta$ leaves $T_1$. The overlap $O_1$ is a
trapezoid of height $1/3$ with horizontal sides of lengths
$5/4-\sec\theta$ and $5/4-\cos\theta$. Thus
\[
 |T_1|=\frac{\tan\theta-\theta}{2},\qquad
 |O_1|=\frac{5/2-\sec\theta-\cos\theta}{6}.
\]
By reflection, $|T_2|=|T_1|$ and $|O_2|=|O_1|$. For
$k=\sqrt{|T_1|/|O_1|}=\sqrt{|T_2|/|O_2|}$, we have $k^2<0.083$.

To estimate $\mathrm L_{E_1}^\nabla$, $\mathrm L_{E_2}^\nabla$ and
$\mathrm L_M^\nabla$, we choose for each region two concentric disks
of radii $r<R$ such that the region is star-shaped with respect to the
inner disk and lies inside the outer disk.
The two-disk estimate \cite[Theorem~2.3]{CostabelDauge2015}
then gives the upper bound $1/\sin(\tfrac12\arcsin(r/R))$
for the corresponding constant.
For $E_1$ the disks are centered at $(x_E,y_E)$, and for $M$ at $(x_M,y_M)$, where
\[
 x_E=\frac98,\qquad y_E=x_E\tan(\theta/2),\qquad
 x_M=y_M=\frac{9}{4(1+\cos\theta+\sin\theta)}.
\]
The table gives the radii and the resulting bounds for these centers.
The equalities in the last column define the positive constants
$\varkappa_1$ and $\varkappa_2$.
\[
\begin{array}{c|c|c|c|c}
 \text{domain} & \text{center} & r & R & \text{upper bound}\\ \hline
 E_1 &(x_E,y_E)&1/8&\sqrt{r^2+y_E^2}
 &\mathrm L_{E_1}^\nabla\le3.529=\sqrt{1+\varkappa_1^2}\\
 M &(x_M,x_M)&5/4-x_M&\sqrt{r^2+x_M^2}
 &\mathrm L_M^\nabla\le7.756=\sqrt{1+\varkappa_2^2}
\end{array}
\]
Reflection across $y=x$ gives the same bound for $E_2$ as for $E_1$.

Let $\Gamma_Q$ be the smallest
constant such that $\|h\|_Q^2\le\Gamma_Q\|g\|_Q^2$ for every
$w=h+ig\in\mathfrak{F}_{\circ}(Q)$. By \eqref{fried-ident} on $Q$,
$(\mathrm L_Q^\nabla)^2=1+\Gamma_Q$, so it suffices to bound $\Gamma_Q$.

Since $\mean{h}_Q=0$ and $Q$ is the union of $M,T_1,T_2$, we have
\begin{equation}\label{quarter-split}
 \|h\|_Q^2\le\|h-\mean{h}_M\|_Q^2
 =\|h-\mean{h}_M\|_M^2+\|h-\mean{h}_M\|_{T_1\cup T_2}^2.
\end{equation}
Since $w-\mean{w}_M\in\mathfrak{F}_{\circ}(M)$, it follows from
\eqref{fried-ident} and the bound on $\mathrm L_M^\nabla$ that
\begin{equation}\label{quarter-middle}
 \|h-\mean{h}_M\|_M
 \le\sqrt{(\mathrm L_M^\nabla)^2-1}\,\|g-\mean{g}_M\|_M
 \le\varkappa_2\,\|g\|_M.
\end{equation}

For the second term, consider one tip $T$ and its end region $E$.
We use the overlap $O=E\cap M$ and write
\[
 h-\mean{h}_M=\left(h-\mean{h}_O\right)+\left(\mean{h}_O-\mean{h}_M\right).
\]
For $h-\mean{h}_O$, the triangle and Cauchy--Schwarz inequalities give
\[
 \|h-\mean{h}_O\|_T
 \le \|h-\mean{h}_E\|_T+k\|h-\mean{h}_E\|_O
 \le \sqrt{1+k^2}\,\|h-\mean{h}_E\|_E,
\]
where $k=\sqrt{|T|/|O|}$ and $E=T\cup O$. 

Similarly, using \eqref{fried-ident} on $E$ and the bound on
$\mathrm L_E^\nabla$, we obtain
\[
\|h-\mean{h}_E\|_E\le\varkappa_1\,\|g\|_E.
\]
The difference $\mean{h}_O-\mean{h}_M$ is the mean of
$h-\mean{h}_M$ over $O$. Thus,
\[
 \sqrt{|T|}\,|\mean{h}_O-\mean{h}_M|\le k\|h-\mean{h}_M\|_O.
\]

Combining the two estimates on a single tip $T_j$ gives
\[
 \|h-\mean{h}_M\|_{T_j}
 \le\varkappa_1 \sqrt{1+k^2}\,\|g\|_{E_j}
      +k\|h-\mean{h}_M\|_{O_j}.
\]
Since $E_1$ and $E_2$ are disjoint, applying the triangle inequality
in $\mathbb R^2$ to the estimates for $j=1,2$ gives
\[
 \begin{aligned}
 \|h-\mean{h}_M\|_{T_1\cup T_2}
 &\le\varkappa_1 \sqrt{1+k^2}\,\|g\|_{E_1\cup E_2}\\
 &\quad +k\|h-\mean{h}_M\|_{O_1\cup O_2}.
 \end{aligned}
\]
As $E_1\cup E_2\subset Q$ and $O_1\cup O_2\subset M\subset Q$,
it follows from \eqref{quarter-middle} that
\begin{equation}\label{quarter-tips}
 \|h-\mean{h}_M\|_{T_1\cup T_2}
 \le \bigl(\varkappa_1\sqrt{1+k^2}+k\varkappa_2\bigr)\|g\|_Q.
\end{equation}

Substituting the squared estimates \eqref{quarter-middle} and
\eqref{quarter-tips} into \eqref{quarter-split} and using
$\|g\|_M\le\|g\|_Q$, we obtain
\[
 \|h\|_Q^2\le
 \Bigl[\varkappa_2^2+\bigl(\varkappa_1\sqrt{1+k^2}+k\varkappa_2\bigr)^2\Bigr]\|g\|_Q^2
 \qquad\forall w=h+ig\in\mathfrak{F}_{\circ}(Q).
\]
Using $k^2<0.083$ and the values of $\varkappa_1$ and $\varkappa_2$
from the table, we conclude that
\[
 \begin{aligned}
 \left(\mathrm L_Q^\nabla\right)^2=1+\Gamma_Q
 &\le 1+\varkappa_2^2+\bigl(\varkappa_1\sqrt{1+k^2}+k\varkappa_2\bigr)^2<9.65^2=1+\varkappa_Q^2,
 \end{aligned}
\]
where the last equality defines $\varkappa_Q>0$.

\paragraph*{The whole strip.}
To obtain a bound on $\mathrm L_D$, we seek a constant $C<1$ such that
\begin{equation}\label{strip-global-bound}
 \operatorname{Re}\int\limits_D w^2\dd A\le C\|w\|_D^2
 \qquad\forall  w\in\mathfrak{F}_{\circ}(D).
\end{equation}
By \eqref{K-def}, this inequality gives $K\le C$ and the bound
\[
(\mathrm L_D^\nabla)^2=\dfrac{2}{1-K}\le \dfrac{2}{1-C}.
\]
The bound for $\mathrm L_D$
then follows from $\mathrm L_D^2=\frac12\left(1+(\mathrm L_D^\nabla)^2\right)$.

Since $\Gamma_Q<\varkappa_Q^2$, we have
\[
 \|h\|_Q^2\le\varkappa_Q^2\|g\|_Q^2
 \qquad\forall w=h+ig\in\mathfrak{F}_{\circ}(Q).
\]
$D$ consists of four non-overlapping quarters. Each quarter $U$ is a rotation of $Q$, so the
same inequality holds on $U$ for every $w\in\mathfrak{F}_{\circ}(U)$.

Now consider any $w\in\mathfrak{F}_{\circ}(D)$ whose real part has
zero mean on every quarter. On each $U$, $w$ has mean
$i\mean{g}_U$. Applying the inequality on $U$ to $w-i\mean{g}_U$ gives
\[
 \|h\|_U^2\le\varkappa_Q^2\|g-\mean{g}_U\|_U^2
          \le\varkappa_Q^2\|g\|_U^2.
\]
Summing over the four quarters gives $\|h\|_D^2\le\varkappa_Q^2\|g\|_D^2$.
Thus, if $\mean{h}_U=0$ on every quarter $U$, then
\eqref{strip-global-bound} holds with
\[
 C=K_0:=1-\frac{2}{1+\varkappa_Q^2}.
\]
For a general $w\in\mathfrak{F}_{\circ}(D)$, $\operatorname{Re}\displaystyle\int\limits_D w^2\dd A$ may exceed $K_0\|w\|_D^2$.
We denote the difference by
\[
 B(w):=\operatorname{Re}\int\limits_D w^2\dd A-K_0\|w\|_D^2.
\]
An estimate $B(w)\le(C-K_0)\|w\|_D^2$ with $C<1$ would give the desired constant in \eqref{strip-global-bound}.
We now decompose $w$ as
\[
w(z)=w_{\rm ee}(z)+w_{\rm eo}(z)+w_{\rm oe}(z)+w_{\rm oo}(z),
\]
where
\[
 \begin{aligned}
 w_{\rm ee}(z)&=\frac14\bigl(w(z)+\overline{w(-\bar z)}+\overline{w(\bar z)}+w(-z)\bigr),\\
 w_{\rm eo}(z)&=\frac14\bigl(w(z)+\overline{w(-\bar z)}-\overline{w(\bar z)}-w(-z)\bigr),\\
 w_{\rm oe}(z)&=\frac14\bigl(w(z)-\overline{w(-\bar z)}+\overline{w(\bar z)}-w(-z)\bigr),\\
 w_{\rm oo}(z)&=\frac14\bigl(w(z)-\overline{w(-\bar z)}-\overline{w(\bar z)}+w(-z)\bigr).
 \end{aligned}
\]
The first letter of the subscript describes the real part in $x$ and the second in $y$,
with $\rm e$ for even and $\rm o$ for odd. Both $\overline{w(-\bar z)}$
and $\overline{w(\bar z)}$ are holomorphic on $D$. Since $D$ is symmetric
about both coordinate axes, all four terms in each formula have the same
$L_2(D)$ norm as $w$ and zero mean on $D$. Thus $w_\alpha\in\mathfrak{F}_{\circ}(D)$ for each
$\alpha\in\{\mathrm{ee},\mathrm{eo},\mathrm{oe},\mathrm{oo}\}$.

For each $w_\alpha$ and each coordinate, the imaginary part
is odd when the real part is even, and even when the real part is odd.

Taking real and imaginary parts of the decomposition of $w$ gives
$h=\sum\limits_\alpha\operatorname{Re}w_\alpha$ and $g=\sum\limits_\alpha\operatorname{Im}w_\alpha$.
In terms of $h$ and $g$, inequality \eqref{strip-global-bound} reads
\[
 \int\limits_D(h^2-g^2)\dd A\le C\int\limits_D(h^2+g^2)\dd A.
\]
In each cross term of $h^2$ or $g^2$, one factor is even and the other
is odd in at least one of the variables $x$ and $y$. Hence their product
is odd in that variable, and its integral over $D$ vanishes by symmetry.
Consequently,
\[ \|w\|_D^2=\|h\|_D^2+\|g\|_D^2=\sum_\alpha\bigl(\|\operatorname{Re}w_\alpha\|_D^2+\|\operatorname{Im}w_\alpha\|_D^2\bigr)=\sum_\alpha\|w_\alpha\|_D^2. \]
Let $C_\alpha$ be a constant for which \eqref{strip-global-bound} holds in class $\alpha$. Then
\[
 \operatorname{Re}\int\limits_D w^2\dd A
 =\sum_\alpha\operatorname{Re}\int\limits_D w_\alpha^2\dd A
 \le\sum_\alpha C_\alpha\|w_\alpha\|_D^2
 \le\bigl(\max_\alpha C_\alpha\bigr)\|w\|_D^2.
\]
Thus \eqref{strip-global-bound} holds on $\mathfrak{F}_{\circ}(D)$ with $C=\max_\alpha C_\alpha$.

Let $w=h+ig$ belong to class $\alpha$. Each of the other three quarters of $D$ can be obtained from $Q$ by reflection in one or both coordinate axes.
Since $h$ is even or odd in each variable, these reflections preserve
the mean of $h$ or change its sign.
Thus, if $\mean{h}_Q=0$, then $h$ has zero mean on every quarter.
Applying \eqref{strip-global-bound} with $C=K_0$ gives
\begin{equation}\label{strip-zero-mean-bound}
 \mean{h}_Q=0 \quad\Longrightarrow\quad B(w)\le0.
\end{equation}

If $\alpha=\mathrm{ee}$, $h$ is even in both coordinates and all four
quarter means are equal. Their average is $\mean{h}_D=0$, so we can
take $C_{\rm ee}=K_0$.

The rotation $z\mapsto iz$ interchanges the $\mathrm{oe}$ and $\mathrm{eo}$
classes since $\operatorname{Re}w(iz)=h(-y,x)$. As this rotation preserves
area and maps $D$ onto itself, for any $w$ in the $\mathrm{eo}$ class we have
\[
 \operatorname{Re}\int\limits_D w^2(z)\dd A
 =\operatorname{Re}\int\limits_D w^2(iz)\dd A
 \le C_{\rm oe}\int\limits_D |w(iz)|^2\dd A
 =C_{\rm oe}\|w\|_D^2.
\]
Thus we can take $C_{\rm eo}=C_{\rm oe}$. 

It remains to find $C_{\rm oe}$ and $C_{\rm oo}$. Fix
$\alpha\in\{\mathrm{oe},\mathrm{oo}\}$ and choose $p\in\mathfrak F_{\circ}(D)$
in class $\alpha$ with $B(p)>0$. We have $\mean{\operatorname{Re}p}_Q\neq0$.
Otherwise \eqref{strip-zero-mean-bound} would give $B(p)\le0$.
For any $w=h+ig$ in class $\alpha$, set
\[
 t_0=\frac{\mean{h}_Q}{\mean{\operatorname{Re}p}_Q}.
\]
Then $\mean{\operatorname{Re}(w-t_0p)}_Q=0$, so \eqref{strip-zero-mean-bound}
gives $B(w-t_0p)\le0$. Since $B(w-tp)$ is a quadratic polynomial in $t$
with positive coefficient $B(p)$ of $t^2$, its discriminant is nonnegative.
Hence
\begin{equation}\label{strip-product-bound}
 B(w)B(p)\le
 \left(\operatorname{Re}\int\limits_D w(p-K_0\bar p)\dd A\right)^2.
\end{equation}
To estimate the integral on the right, we use the fact that $w$ is
holomorphic. Integration by parts gives
$\displaystyle\int\limits_D w\,\overline{\partial_z V}\dd A=0$ for every
$V\in H^1_0(D;\mathbb C)$, where $\partial_z=(\partial_x-i\partial_y)/2$.
We can therefore subtract $\overline{\partial_z V}$ from the factor
$p-K_0\bar p$ without changing the integral. Applying the Cauchy--Schwarz inequality to the resulting integral gives
\[
 \begin{aligned}
 \left|\operatorname{Re}\int\limits_D w(p-K_0\bar p)\dd A\right|
 =\left|\operatorname{Re}\int\limits_D w\,\overline{\bar p-K_0p-\partial_z V}\dd A\right|\le \|w\|_D\,\|\bar p-K_0p-\partial_z V\|_D.
 \end{aligned}
\]
Combining this estimate with \eqref{strip-product-bound} and using $B(p)>0$,
we obtain
\[
 B(w)\le \frac{\|\bar p-K_0p-\partial_z V\|_D^2}{B(p)}\,\|w\|_D^2.
\]
Thus \eqref{strip-global-bound} holds in class $\alpha$ with
\[
 C_\alpha=K_0+\frac{\|\bar p-K_0p-\partial_z V\|_D^2}{B(p)}.
\]

For each class $\alpha\in\{\mathrm{oe},\mathrm{oo}\}$, we choose $p$ in the form
\[
 p(z)=
 \begin{cases}
 \displaystyle\sum_{j=-16}^{15}a_jz^{2j+1},
 &\alpha=\mathrm{oe},\\[8pt]
 \displaystyle i\sum_{j=-5}^{4}a_jz^{4j+2},
 &\alpha=\mathrm{oo},
 \end{cases}
 \qquad a_j\in\mathbb R.
\]
These functions have the required symmetries and zero mean on $D$.
For $p\ne0$, the quotient in \eqref{K-def} evaluated at $w=p$ provides
a lower bound for $K$. This bound exceeds $K_0$ if and only if $B(p)>0$.
The coefficients $a_j$ are therefore determined by numerical optimization
of this lower bound.

The function $\bar p-K_0p$ changes sign under $z\mapsto -z$ for
$\alpha=\mathrm{oe}$ and under $z\mapsto iz$ for $\alpha=\mathrm{oo}$.
By the chain rule, $\partial_z V$ has the same property if $V(-z)=V(z)$
in the first case and $V(iz)=-iV(z)$ in the second. We therefore take
\[
 V=(|z|^2-1)
 \left(\frac{25}{16}-x^2\right)
 \left(\frac{25}{16}-y^2\right)
 \begin{cases}
 \displaystyle\sum_{m=-17}^{17}
 \left(\frac z{\bar z}\right)^m P_m(|z|^2),
 &\alpha=\mathrm{oe},\\[8pt]
 \displaystyle i\bar z\sum_{m=-5}^{6}
 \left(\frac z{\bar z}\right)^{2m}P_m(|z|^2),
 &\alpha=\mathrm{oo},
 \end{cases}
\]
where $P_m$ are real polynomials of degree at most $8$ and $6$, respectively.
The number of terms in each sum and the polynomial degrees are chosen
to achieve the desired accuracy.

For fixed $p$, we determine the coefficients of $P_m$ by minimizing
the upper bound $C_\alpha$. Since $B(p)>0$, it suffices to minimize
the expression $\|\bar p-K_0p-\partial_z V\|_D^2$ with respect to $V$.

Since the bounds hold for any admissible $V$ and $p$ with $B(p)>0$,
the computed coefficients need not be optimal. For the subsequent
verification, we fix their rounded decimal values and treat them as
exact rational numbers.

With this choice of $p$ and $V$, the integrands in $B(p)$ and
$\|\bar p-K_0p-\partial_z V\|_D^2$ are Laurent polynomials in $z$ and
$\bar z$. The computation of $C_\alpha$ thus reduces to evaluating
finitely many integrals of the form
\[
 \int\limits_D z^j\bar z^k\dd A,\qquad j,k\in\mathbb Z.
\]
Evaluating the analytical expressions for these integrals using interval
arithmetic, we verify that $B(p)>0$ in both cases and obtain
\[
 C_{\rm oe}<0.991129803,\qquad C_{\rm oo}<0.981.
\]
Since $C_{\rm ee}=K_0$ and $C_{\rm eo}=C_{\rm oe}$, we have
$K\le\max_\alpha C_\alpha<0.991129803$.
To bound $K$ from below, we evaluate the quotient in \eqref{K-def}
at $w=p$, where $p$ is chosen for the $\mathrm{oe}$ class. Interval arithmetic gives
\[
 0.991128842<
 \frac{\operatorname{Re}\displaystyle\int\limits_D p^2\dd A}{\|p\|_D^2}
 \le K.
\]
Using $(\mathrm L_D^\nabla)^2=\frac{2}{1-K}$, we arrive at (\ref{Lest}).
\end{proof}


\begin{thebibliography}{99}
\addcontentsline{toc}{section}{\refname}

\bibitem{AbelsTerasawa2009}
\textit{Abels H., Terasawa Y.}
On Stokes operators with variable viscosity in bounded and unbounded domains //
Math. Ann. 2009. V.~344. No.~2. P.~381--429.

\bibitem{AguayoCarrillo2022}
\textit{Aguayo J., Carrillo Lincopi H.}
Analysis of Obstacles Immersed in Viscous Fluids Using Brinkman's Law for Steady Stokes and Navier--Stokes Equations //
SIAM J. Appl. Math. 2022. V.~82. No.~4. P.~1369--1386.

\bibitem{AngotBrinkman1999}
\textit{Angot P.}
Analysis of singular perturbations on the Brinkman problem for fictitious domain models of viscous flows //
Math. Methods Appl. Sci. 1999. V.~22. No.~16. P.~1395--1412.

\bibitem{AngotBruneauFabrie1999}
\textit{Angot P., Bruneau C.-H., Fabrie P.}
A penalization method to take into account obstacles in incompressible viscous flows //
Numer. Math. 1999. V.~81. No.~4. P.~497--520.

\bibitem{BenziEtAl2026}
\textit{Benzi M., Feder M., Heltai L., Mugnaioni F.}
Scalable augmented Lagrangian preconditioners for fictitious domain problems //
Comput. Methods Appl. Mech. Engrg. 2026. V.~450. Art.~118522.

\bibitem{Borgers1990}
\textit{B\"orgers C.}
Domain imbedding methods for the Stokes equations //
Numer. Math. 1990. V.~57. P.~435--451.

\bibitem{Brezzi}
\textit{Brezzi F.}
On the existence, uniqueness and approximation of saddle-point problems arising from lagrangian multipliers //
Rev. Fr. Autom. Inform. Rech. Opér. Anal. Numér. 1974. V.~8. No.~R2. P.~129--151.

\bibitem{cutfem}
\textit{Burman E., Claus S., Hansbo P., Larson M.\,G., Massing A.}
CutFEM: Discretizing geometry and partial differential equations //
Internat. J. Numer. Methods Engrg. 2015. V.~104. No.~7. P.~472--501.

\bibitem{Chen2014}
\textit{Chen L.}
A simple construction of a Fortin operator for the two dimensional Taylor--Hood element //
Comput. Math. Appl. 2014. V.~68. No.~10. P.~1368--1373.

\bibitem{CostabelDauge2015}
\textit{Costabel M., Dauge M.}
On the inequalities of Babu\v{s}ka--Aziz, Friedrichs and Horgan--Payne //
Arch. Ration. Mech. Anal. 2015. V.~217. No.~3. P.~873--898.

\bibitem{xfemfdm}
\textit{Court S., Fournié M., Lozinski A.}
A fictitious domain approach for Fluid--Structure Interactions based on the eXtended Finite Element Method //
ESAIM Proc. Surveys. 2014. V.~45. P.~308--317.

\bibitem{DashevskiEtAl2002}
\textit{Dashevski D., Glowinski R., Kuznetsov Yu., Lipnikov K.}
Fictitious domain based solvers for particulate flows //
Domain Decomposition Methods in Science and Engineering (Lyon, 2000). CIMNE, Barcelona, 2002. P.~353--360.

\bibitem{DauBerCosGir}
\textit{Dauge M., Bernardi C., Costabel M., Girault V.}
On Friedrichs constant and Horgan--Payne angle for LBB condition //
Twelfth International Conference Zaragoza--Pau on Mathematics. Monograf\'ias Matem\'aticas Garc\'ia de Galdeano. 2014. V.~39. P.~87--100.

\bibitem{Dobrovolski}
\textit{Dobrowolski M.}
On the LBB constant on stretched domains //
Math. Nachr. 2003. V.~254--255. No.~1. P.~64--67.

\bibitem{GiraultRaviart1986}
\textit{Girault V., Raviart P.-A.}
Finite Element Methods for Navier--Stokes Equations: Theory and Algorithms.
Springer Series in Computational Mathematics. V.~5. Springer, Berlin, 1986.

\bibitem{GlowinskiKuznetsov2007}
\textit{Glowinski R., Kuznetsov Yu.}
Distributed Lagrange multipliers based on fictitious domain method for second order elliptic problems //
Comput. Methods Appl. Mech. Engrg. 2007. V.~196. No.~8. P.~1498--1506.

\bibitem{GlowinskiPanPeriaux1994}
\textit{Glowinski R., Pan T.-W., P\'eriaux J.}
A fictitious domain method for external incompressible viscous flow modeled by Navier--Stokes equations //
Comput. Methods Appl. Mech. Engrg. 1994. V.~112. No.~1--4. P.~133--148.

\bibitem{Kessler}
\textit{Ke\ss{}ler M.}
Die Ladyzhenskaya-Konstante in der numerischen Behandlung von Str\"omungsproblemen.
Dissertation, Julius-Maximilians-Universit\"at W\"urzburg, 2000.

\bibitem{KoRe2026}
\textit{Kozlov B.\,V., Repin S.\,I.}
A posteriori analysis of approximate solutions found by the fictitious domain method //
Comput. Math. Math. Phys. 2026. V.~66. No.~9. P.~1597--1613.

\bibitem{KuzLip}
\textit{Kuznetsov Yu.\,A., Lipnikov K.\,N.}
3D Helmholtz wave equation by fictitious domain method //
Russian J. Numer. Anal. Math. Modelling. 1998. V.~13. No.~5. P.~371--388.

\bibitem{LadSol}
\textit{Ladyzhenskaya O.\,A., Solonnikov V.\,A.}
Some problems of vector analysis and generalized formulations of boundary-value problems for the Navier--Stokes equations //
J. Soviet Math. 1978. V.~10. No.~2. P.~257--286.

\bibitem{MarchukKuznetsovMatsokin1986}
\textit{Marchuk G.\,I., Kuznetsov Yu.\,A., Matsokin A.\,M.}
Fictitious domain and domain decomposition methods //
Sov. J. Numer. Anal. Math. Modelling. 1986. V.~1. No.~1. P.~3--35.

\bibitem{Mathew}
\textit{Mathew T.\,P.\,A.}
Domain Decomposition Methods for the Numerical Solution of Partial Differential Equations.
Lecture Notes in Computational Science and Engineering, Volume 61, Springer, Berlin, 2008. 

\bibitem{ChizhonkovOlshanskii}
\textit{Ol'shanskii M.\,A., Chizhonkov E.\,V.}
On the best constant in the inf--sup condition for elongated rectangular domains //
Mat. Zametki. 2000. V.~67. No.~3. P.~387--396.
English translation in Math. Notes. 2000. V.~67. No.~3. P.~325--332.

\bibitem{Repin2002}
\textit{Repin S.\,I.}
A posteriori estimates for the Stokes problem //
Zap. Nauchn. Sem. POMI. 1999. V.~259. P.~195--211.
Also published in J. Math. Sci. (New York). 2002. V.~109. No.~5. P.~1950--1964.

\bibitem{RepinGruyter}
\textit{Repin S.}
A posteriori estimates for partial differential equations.
Walter de Gruyter GmbH \& Co. KG, Berlin, 2008.

\bibitem{Repin2015}
\textit{Repin S.}
Estimates of the distance to the set of solenoidal vector fields and applications to a posteriori error control //
Comput. Methods Appl. Math. 2015. V.~15. No.~4. P.~515--530.

\bibitem{Repin2017}
\textit{Repin S.}
On projectors to subspaces of vector valued functions subject to conditions of the divergence free type //
Zap. Nauchn. Sem. POMI. 2017. V.~459. P.~83--103.

\bibitem{Repin2025}
\textit{Repin S.\,I.}
A posteriori identities for the generalised Stokes problem //
Differ. Equ. 2025. V.~61. No.~5. P.~730--752.

\bibitem{ReSabook}
\textit{Repin S.\,I., Sauter S.\,A.}
Accuracy of Mathematical Models. Dimension Reduction, Homogenization, and Simplification.
EMS Tracts Math. V.~33. European Mathematical Society, Berlin, 2020.

\bibitem{Saul}
\textit{Saul'ev V.\,K.}
Solution of certain boundary-value problems on high-speed computers by the fictitious-domain method //
Sibirsk. Mat. Zh. 1963. V.~4. No.~4. P.~912--925.

\bibitem{ShenWen2026}
\textit{Shen J., Wen X.}
An Efficient Spectral Method for Fourth-Order PDEs in Complex Geometries //
J. Sci. Comput. 2026. V.~106. Art.~46.

\bibitem{Te}
\textit{Temam R.}
Navier--Stokes Equations: Theory and Numerical Analysis.
Studies in Mathematics and its Applications. V.~2. North-Holland, Amsterdam, 1979.

\bibitem{Vab}
\textit{Vabishchevich P.\,N.}
The Fictitious Domain Method in Mathematical Physics. Moscow: Moscow State University Press, 1991 (in Russian).

\bibitem{YuEtAl2016}
\textit{Yu Z., Lin Z., Shao X., Wang L.-P.}
A parallel fictitious domain method for the interface-resolved simulation of particle-laden flows and its application to the turbulent channel flow //
Eng. Appl. Comput. Fluid Mech. 2016. V.~10. No.~1. P.~160--170.

\bibitem{zhou2017}
\textit{Zhou G.}
The fictitious domain method with $H^1$-penalty for the Stokes problem with Dirichlet boundary condition //
Appl. Numer. Math. 2018. V.~123. P.~1--21.

\bibitem{ZhouL22018}
\textit{Zhou G.}
The fictitious domain method with $L^2$-penalty for the Stokes problem with the Dirichlet boundary condition //
Numer. Methods Partial Differential Equations. 2018. V.~34. No.~3. P.~881--905.

\end{thebibliography}
\end{document}